\documentclass[11pt,final]{amsart}
\usepackage{amsmath,amssymb,amsthm,amsfonts,mathrsfs,amsopn}
\usepackage[all]{xy}
\usepackage{dsfont}
\usepackage{hyperref}
\usepackage{color}
\usepackage{esint}
\usepackage{mathtools}
\mathtoolsset{showonlyrefs}
\usepackage{slashed}
\usepackage{microtype}
\usepackage{showkeys}
\usepackage{bbm}
\newcommand{\indfun}{\mathbbm{1}}  % 示性函数，使用新名字%\usepackage{MnSymbol}
\makeatletter
\newsavebox{\@brx}
\newcommand{\llangle}[1][]{\savebox{\@brx}{\(\m@th{#1\langle}\)}%
  \mathopen{\copy\@brx\kern-0.5\wd\@brx\usebox{\@brx}}}
\newcommand{\rrangle}[1][]{\savebox{\@brx}{\(\m@th{#1\rangle}\)}%
  \mathclose{\copy\@brx\kern-0.5\wd\@brx\usebox{\@brx}}}
\makeatother
  
\usepackage{tikz-cd}

\usepackage{faktor}

\newcommand{\tnorm}[1]{%
  \left\vert\kern-0.3ex\left\vert\kern-0.3ex\left\vert #1 \right\vert\kern-0.3ex\right\vert\kern-0.3ex\right\vert
}

\usepackage[margin=0.9in]{geometry}

\usepackage[obeyDraft]{todonotes}

\newcommand{\p}{\partial}
\newcommand{\R}{\mathbb{R}}
\newcommand{\C}{\mathbb{C}}
\newcommand{\T}{\mathbb{T}}

\newcommand{\D}{\slashed{D}}
\newcommand{\pd}{\slashed{\partial}}
\newcommand{\dd}{\mathop{}\!\mathrm{d}}
\newcommand{\sph}{\mathbb{S}}

\newcommand{\eps}{\varepsilon}

\newcommand{\pD}{\mathbf{D}}
\newcommand{\Abracket}[1]{\left<#1\right>} % angle bracket 
\newcommand{\parenthesis}[1]{\left(#1\right)} % round bracket
\newcommand{\braces}[1]{\left\{#1\right\}} % curly bracket

\newcommand{\Id}{\operatorname{Id}}

\newcommand{\bZ}{\mathbb{Z}}

\DeclareMathOperator{\dist}{dist}
\DeclareMathOperator{\Dom}{Dom}
\DeclareMathOperator{\dv}{\dd{vol}}

\DeclareMathOperator{\Eigen}{Eigen}

\DeclareMathOperator{\Mtp}{Multi} % multiplicity

\DeclareMathOperator{\proj}{Pr}
\DeclareMathOperator{\Span}{Span}

\DeclareMathOperator{\Spect}{Spect}

\DeclareMathOperator{\up}{up}
\DeclareMathOperator{\down}{down}

\newtheorem{thm}{Theorem}[section]

\newtheorem{lemma}[thm]{Lemma}

\newtheorem{rmk}[thm]{Remark}
\newtheorem{eg}{Example}

\title[Periodic solutions via monotonicity trick]{A monotonicity trick for stationary nonlinear Dirac equations on flat tori}

\subjclass[2020]{35A01, 35J46, 35J50, 35Q70, 81Q05}

\thanks{The authors are supported by Beijing Natural Science Foundation No. 1262018.
\\
\indent R.W. is supported by the Fundamental Research Funds for the Central Universities, the Beijing Institute of Technology Research Fund Program for Young Scholars}

\keywords{nonlinear Dirac equation, stationary periodic solutions, Soler-type nonlinearity, monotonicity trick, Pohozaev type condition
}

\author[W. Jiang]{Wentao Jiang}
\address{Wentao Jiang, School of Mathematics and Statistics, Beijing Institute of Technology, Zhongguancun South Street No. 5, 100081 Beijing, P.R. China.}
\email{wentao.jiang@bit.edu.cn}

\author[R. Wu]{Ruijun Wu}
\address{Ruijun Wu, School of Mathematics and Statistics, Beijing Institute of Technology, Zhongguancun South Street No. 5, 100081 Beijing, P.R. China.}
\email{ruijun.wu@bit.edu.cn}

\author[F. Zhang]{Fuping Zhang}
\address{Fuping Zhang, School of Mathematics and Statistics, Beijing Institute of Technology, Zhongguancun South Street No. 5, 100081 Beijing, P.R. China.}
\email{fuping.zhang@bit.edu.cn}
\begin{document}
\begin{abstract}
    We study the stationary nonlinear Dirac equation on a three-dimensional torus with frequency~$a$. 
    The main difficulty arises from the degeneracy of the nonlinear potential along a Lorentz null cone.
    By introducing an augmented function space and considering a larger class of deformations, we define minimax levels that are nonincreasing in the frequency~$a$. 
    Then we employ Struwe's monotonicity trick to obtain a Palais--Smale sequence which satisfies an additional Pohozaev-type condition. 
    This guarantees the criticality of minimax levels for almost every~$a\in(0,m)$. 
    Furthermore, by splitting off a circle factor and reducing the equation to a two-dimensional torus, we obtain solutions at large frequencies and allow nonlinearities with higher growth exponents. 

\end{abstract}

\maketitle

\section{Introduction}

We are concerned with the following nonlinear Dirac equation
\begin{align}\label{eq:NDE-spatial}
    -\sum_{j=1}^3 i\gamma^0\gamma^j\p_j\psi + m\gamma^0\psi =a\psi + \p F
\end{align}
on a flat three-dimensional torus~$\T^3$ with any given periods in three coordinates. 
Here~$m>0$ stands for the mass,~$a>0$ is a temporal frequency,~$F\colon \T^3\times \C^4\to \R$ is the nonlinearity standing for the self-coupling interaction and~$\p F(\psi(x))\equiv \p_\psi F(x,\psi(x))$ denotes the Nemytskii operator associated to~$F$.
The gamma matrices~$\gamma^\mu$ are recalled in Section~\ref{sect:prelim}.
Then~$\sum_{\mu} i\gamma^\mu \p_\mu$ is the four-dimensional space-time Dirac operator.

Equations of this form have been widely studied in physics, chemistry, and mathematics, see~\cite{Esteban2002overview,Ranada1983Classical,Thaller1992Dirac}  and the references therein.
They are governed by a general simple Dirac equation in the Minkowski spacetime, namely
\begin{align}\label{eq:NDE-spacetime}
    \sum_{\mu=0}^3 i\gamma^\mu\p_\mu \Psi - m \Psi +\gamma^0 \p_\Psi F(\cdot,\Psi)=0, \qquad \mbox{ in } \; \R^{1+3}. 
\end{align}
Here~$x^0$ stands for the time coordinate, and the equation is hyperbolic. 
Suppose that the nonlinearity~$F$ is invariant under phase rotation and does not depend on the time coordinate explicitly:
\begin{align}\label{eq:phase rotation invariance}
    F((x^0,\vec{x}), e^{i\theta}\psi)=F(\vec{x},\psi), \qquad \forall x^0\in\R, \quad \forall e^{i\theta} \in U(1). 
\end{align}
In this case one can consider an ansatz 
\begin{align}\label{eq:ansatz}
    \Psi(x^0, \vec{x}) = e^{-iax^0}\psi(\vec{x})
\end{align}
for some~$a\in \R\setminus\braces{0}$. 
Note that~$|\Psi|^2=|\psi|^2$, so~$\Psi$ and~$\psi$ possess the same probability density, and as time evolves the state is essentially unchanged in shape. 
For such an ansatz the equation can be reduced to~\eqref{eq:NDE-spatial}, known as the \emph{stationary Dirac equation}.
The solutions are called stationary solutions. 

The Dirac equations on~$\R^3$ date back to~\cite{Dirac1928The1,Dirac1928The2}.
A significant application of such equations was given in~\cite{Finkelstein1951Non-linea} and~\cite{Soler1970Classical}, based on which the Soler-type nonlinearity was shaped.
In the Soler model, the nonlinearity is a function of the Lorentz scalar~$\bar{\psi}\psi=\Abracket{\gamma^0\psi,\psi}$, which degenerates along the Lorentz null cone
\begin{align}
    \mathcal{N}\coloneqq\braces{\psi\in \C^4\mid \bar{\psi}\psi=0}.
\end{align}
This cone causes some degeneracy of such equations and the corresponding variational problems, which is the main obstacle for variational analysis. 
Using a radial ansatz, the authors of~\cite{Balabane1988Existence,Balabane1990Existence,Cazenave1986Existence, Merle1988Existence} applied the shooting method to find radially localized solutions. 
A variational approach was developed in~\cite{EstebanSere1995stationary}, and a perturbation method was used in~\cite{Ounaies2000perturbations}.
In quantum field theories, it is also desirable to study equations with Soler-type nonlinearities on compact manifolds, which motivates our research on this equation on the three-dimensional torus. 

The particle models in~\cite{Finkelstein1951Non-linea} and~\cite{Soler1970Classical} have nonlinearities of quartic growth in~$\psi$. 
This is super-critical with respect to the Sobolev embedding, since~$H^{\frac{1}{2}}$ embeds only in~$L^3$ in three-dimensional domains.  
In this work we can only deal with the subcritical case.

To be precise, we impose the following hypotheses on the nonlinearity~$F$.
Let~$F\colon \mathbb{T}^3\times \C^4\to \R_+$ be a function defined on the trivial spinor bundle of~$\mathbb{T}^3$. 
Suppose that there exist constants~$A_j>0$,~$1\leq j\leq 5$, and~$\nu>1$,~$2<\alpha_1\leq\alpha_2<3$,~$\alpha\in (0,1)$,~$\beta>3$ such that
\begin{itemize}
    \item[(F0)] $F$ is invariant under phase rotation, i.e.,~$F(x,e^{i\theta}\psi)=F(x,\psi)$, ~$\forall \theta\in\R$;
    \item[(F1)] $ 0 \leq F(x,\psi) \leq A_1 \big( |\psi|^{\alpha_1} + |\psi|^{\alpha_2} \big)$, $\forall x\in\mathbb{T}^3$ and $\forall \psi \in \mathbb{C}^4 $;

    \item[(F2)] \( F \in C^{1,\alpha}_{\rm loc} \), $F(x,0) =0 $, $\p_\psi F(x,0)=0$, and
          \( |\p_{\psi} F(x,\psi)| \leq A_2 |\psi|^{\alpha_2 - 1} \) for \( |\psi| \) large;

    \item[(F3)] \(  \p_\psi F(x,\psi)[\psi]\geq \alpha_1 F(x,\psi) \);

    \item[(F4)] \( F(x,\psi) \geq A_3 |\bar{\psi}\psi|^\nu - A_4 \);

    \item[(F5)] $|\p_\psi F(x,\psi)| \leq A_5 \left( 1+ F(x,\psi)^{\frac{1}{\beta}} \right) |\psi|$,~$\forall \psi \in \mathbb{C}^4$,~$\forall x\in\mathbb{T}^3$. 
\end{itemize}
The assumption (F5) here is weaker than the following assumption in~\cite{EstebanSere1995stationary} and~\cite{WZ2026Stationary}:
\begin{itemize}
    \item[] for any~$\delta > 0$, there exists a constant~$C_\delta > 0$ such that $\forall \psi \in \mathbb{C}^4$,~$\forall x\in\mathbb{T}^3$,
        \begin{align}
        |\p_\psi F(x,\psi)| \leq A_5 \left( \delta + C_\delta F(x,\psi)^{\frac{1}{\beta}} \right) |\psi|.
        \end{align}
\end{itemize}
Note also that by (F1) and (F4) we necessarily have~$\nu\leq \frac{\alpha_2}{2}<\frac{3}{2}$.
Examples of such nonlinearities were discussed in~\cite{WZ2026Stationary}.
In~\cite{WZ2026Stationary}, the authors studied the existence via a perturbation scheme. 
By adding a small coercive perturbation, they first obtained nonzero solutions of the perturbed equation, and then passed to the limit to get a nonzero solution of the stationary equation~\eqref{eq:NDE-spatial} whenever the minimax level is positive and sufficiently small. 
As a consequence, they can obtain nonzero solutions if the temporal frequency~$a$ is sufficiently close to the mass~$m$.

However, in~\cite{EstebanSere1995stationary} the existence of stationary localized solutions was obtained for each~$a\in (0,m)$.
It is natural to wonder whether one can obtain such a result on a three-dimensional torus.
As a first step we prove the following. 

\begin{thm}\label{thm:existence below m}
    Assume {\rm(F0-5)}. 
    For almost every~$a\in (0,m)$, there exists a nonzero~$C^{1,\alpha}$ solution of~\eqref{eq:NDE-spatial}. 
\end{thm}

The idea is based on a monotonicity trick, originally owed to M. Struwe~\cite{Struwe1988existence, Struwe1990existence}, see also~\cite{Ding1999,Jeanjean1997,Jeanjean1999existence,Jeanjean2001bounded,Struwe2008variational}. 
Indeed, observe that the equation~\eqref{eq:NDE-spatial} has a variational functional which is monotonically non-increasing in the frequency~$a$. 
This indicates that the minimax levels should also be monotonically non-increasing in~$a$, provided that the minimax levels are defined properly using suitably chosen deformations. 
This will in turn imply the almost everywhere differentiability of the minimax levels with respect to~$a$. 

At every frequency~$a$ where the minimax level is differentiable, Struwe's monotonicity argument controls the $L^2$-norm of a Palais--Smale sequence, since the frequency enters the functional through the squared $L^2$-norm.
To obtain a critical point, we still need to control the sequence in~$H^{1/2}$.
Under our growth assumptions, a direct estimate suffices when~$\beta>7/2$.
To reach the range~$\beta>3$, we introduce an auxiliary real parameter that acts by rescaling the amplitude of the spinor, following the augmented-space approach of Jeanjean~\cite{Jeanjean1997} and Ikoma and Tanaka~\cite{IkomaNorihisa}.
Differentiation in this additional direction allows us to choose the sequence so that~$dJ_a(\psi_n)[\psi_n]\to0$.
We call a Palais--Smale sequence satisfying this additional condition a \emph{Pohozaev--Palais--Smale sequence}, or a \emph{PPS sequence} for short.
By~{\rm(F3)}, the additional condition bounds the integral of the nonlinear potential along the sequence, which allows us to prove that a subsequence converges strongly in~$H^{1/2}$.

% Then we can show that the above minimax level is critical provided it is differentiable at~$a$: if not, the deformation class we use will also give a Palais--Smale sequence which is bounded in~$L^2$. 
% Up to this point, we can establish the existence of a strongly convergent subsequence whose limit is a critical point, provided that \(\beta > \frac{7}{2}\). 
% However, we observe that the leading term in the integral of \(F\) can be dominated by the Pohozaev-type condition. 
% If we can control this Pohozaev-type term directly, the restriction can be relaxed to \(\beta > 3\). 
% To achieve this, we are inspired by Jeanjean \cite{Jeanjean1997} and Ikoma and Tanaka \cite{IkomaNorihisa}, who used auxiliary functionals on augmented spaces to bring in the Pohozaev-type condition and build suitable deformations. 
% In our case we consider~\(H^{\frac{1}{2}}(\mathbb{T}^3, \mathbb{C}^4) \times \mathbb{R}\) to obtain a Palais-Smale sequence that also satisfies the Pohozaev-type condition, which we refer to as a~\emph{Pohozaev--Palais--Smale sequence}, or \emph{PPS sequence} for short.
% The monotonicity in~$a$ yields a uniform~$L^2$ bound for this PPS sequence. 
% Finally, by controlling the leading term of the integral of \(F\), we establish that this sequence admits a strongly convergent subsequence when \(\beta > 3\).

Note that we are essentially using a weaker version of Struwe's monotonicity trick, since the monotonicity argument gives a uniform~$L^2$ bound for the sequence. A separate estimate is needed to control its~$H^\frac{1}{2}$ norm. 
As commented in~\cite{Jeanjean1999existence,Jeanjean2001bounded}, the monotonicity trick usually requires a bound in the full norm, here for us the~$H^{\frac{1}{2}}$-norm, of the sequence. 
Thus we have to prove the boundedness for the extracted Palais--Smale sequence with the help of the structural assumptions and the asymptotic Pohozaev condition.
This is also the methodological novelty of this piece of work. 

In contrast with the perturbation methods in~\cite{EstebanSere1995stationary,WZ2026Stationary}, via the monotonicity trick and the Pohozaev--Palais--Smale condition the degeneracy of~$F$ along the null cone~$\mathcal{N}$ does not cause severe difficulty in the variational analysis, as long as the growth constraints above are satisfied. 
This leads us to expect that nontrivial solutions exist for every~$a\in (0,m)$.

\

Recently, the authors of~\cite{WuZhang2027splitting} established the existence of stationary solutions by splitting off a circle factor.
The equation is thus reduced to a spatial Dirac equation on a two-dimensional torus, and the frequecy~$a$ can be taken to be close to the new spectral thresholds. 
In particular, the frequency can be greater than the mass~$m$, and can even be arbitrarily large. 
Combining the splitting method and the above monotonicity trick, we can obtain a generic existence result. 

More precisely, we consider the torus~$\T^3=\faktor{\R^3}{\Gamma(\ell_1,\ell_2,\ell_3)}$ and spinors of the form 
\begin{align}\label{eq:spliting-intro}
    \psi(x_1,x_2,x_3)=\varphi(x_1,x_2) e^{i\zeta x_3}
\end{align}
with~$\zeta \in \mathbb{Z}\frac{2\pi}{\ell_3}$. 
For such an ansatz to be admissible for the stationary equation~\eqref{eq:NDE-spatial}, the assumptions on~$F$ have to be adapted: there exist constants~$A_j>0$,~$1\leq j\leq 5$, and~$\nu>1$,~$2<\alpha_1\leq\alpha_2<4$,~$\alpha\in(0,1)$,~$\beta>2$ such that 
\begin{itemize} 
    \item[(F0')] $F$ is invariant under phase rotation and does not depend on the third coordinate~$x^3$ in~$\T^3$. Hence we can view~$F$ as defined on~$\T^2\times\C^4$. 
    \item[(F1')] $ 0 \leq F(x,\varphi) \leq A_1 \big( |\varphi|^{\alpha_1} + |\varphi|^{\alpha_2} \big)$, $\forall x\in\T^2$ and $\forall \varphi \in \mathbb{C}^4 $;

    \item[(F2')] \( F \in C^{1,\alpha}_{loc} \), $F(x,0) =0 $, $\p_\psi F(x,0)=0$, and
          \( |\p_{\varphi} F(x,\varphi)| \leq A_2 |\varphi|^{\alpha_2 - 1} \) for \( |\varphi| \) large;

    \item[(F3')] \(  \p_\varphi F(x,\varphi)[\varphi]\geq \alpha_1 F(x,\varphi) \);

    \item[(F4')] \( F(x,\varphi) \geq A_3 |\bar{\varphi}\varphi|^\nu - A_4 \);

    \item[(F5')] $|\p_\varphi F(x,\varphi)|  \leq A_5 \left(1 + F(x,\varphi)^{\frac{1}{\beta}} \right) |\varphi|$, $\forall \varphi \in \mathbb{C}^4$,~$\forall x\in\mathbb{T}^2$. 
\end{itemize}
These assumptions pose weaker constraints in the growth orders, but require a stronger symmetry:~$F$ should be independent of one circle direction, say~$x_3$.
Under such assumptions,~\eqref{eq:NDE-spatial} reduces to a nonlinear Dirac equation on~$\T^2$ of the form~\eqref{eq:NDE on T2}. 
Now that the reduced equation is posed on a two-dimensional torus, its critical Sobolev exponent is~$4$, which allows us to treat nonlinear potentials with growth exponents less than~$4$, better than the sub-cubic growth constraint. 
Let
\begin{align}
    \mathcal{A}\coloneqq \braces{t>0\mid |\zeta|<t<\sqrt{|\zeta|^2+m^2}, \mbox{ for some } \zeta\in \mathbb{Z}\frac{2\pi}{\ell_3}}. 
\end{align}

\begin{thm}\label{thm:existence (zeta,sqrt(zeta^2+m^2)}
    Assume {\rm(F0'-5')}. 
    Then for almost all~$a\in \mathcal{A}$, there exists a nonzero~$C^{1,\alpha}$ solution of~\eqref{eq:NDE-spatial} of the form~\eqref{eq:spliting-intro}. 
\end{thm}

The idea of splitting out a circle factor was inspired by the radial ansatz in~\cite{Soler1970Classical} as well as the reduction process on product manifolds in~\cite{SireXu2023variational}, which dates back to~\cite{Schoen1989variational}. 
Aside from this, the strategy of using the monotonicity trick and of using the PPS sequence is the same as above.

The frequency range~$\mathcal{A}$ is the union, over all circle modes~$\zeta\in\frac{2\pi}{\ell_3}\mathbb{Z}$, of the intervals~$(|\zeta|,\sqrt{\zeta^2+m^2})$ on which the reduced functional has the required linking geometry.
However, this is indeed more than a technical restriction. 
As we will see in Remark~\ref{rmk:optimal rmk}, for the Soler nonlinearity~$F(\psi)=|\bar{\psi}\psi|^{3/2}$, every nonzero solution of the form~\eqref{eq:spliting-intro} with a prescribed mode $\zeta\neq0$ satisfies
$|a|>|\zeta|$.
Thus the lower endpoint is sharp for a prescribed nonzero mode under assumptions {\rm(F0'--F5')}.
At frequencies~$0<a\leq|\zeta|$, solutions may still occur in other modes or with more general dependence on~$x_3$.
We expect the stationary equation to admit a nonzero solution for every~$a>0$.

\medskip

There are also attempts in searching for periodic solutions with nonlinearities of the form~$G(|\psi|^2)$ where~$G$ is a coercive function with prescribed growth at the origin and at infinity, see~\cite{DingLiu2014periodic}.
Moreover, localized solutions with periodic exterior forces reflected in the spatial periodicity of~$F$ are considered for example, in~\cite{BartschDing2006Solutions,DingLiu2015Periodic,DingLiu2017Periodic,YangDing2012Stationary}. 
The variational methods for nonlinear Dirac equations on closed spin manifolds, which include the torus model case, are deeply investigated in~\cite{DingLiXu2016bifurcation,Isobe2011,Isobe2011nonlinear,Isobe2020Morse,SireXu2023variational}; see also the references therein. 
\

\ 

The paper is organized as follows. 
We prepare the preliminary materials for the massive Dirac operator, its spectral properties and the variational framework for Theorem~\ref{thm:existence below m} in Section~\ref{sect:prelim}. 
After discussing PPS sequences in Section~\ref{sect:PPS}, we introduce a deformation class which works for~$a$ in a subinterval of~$(0,m)$ and define a minimax level using these deformations in Section~\ref{sect:minimax}. At the end of this section, we also prepare a deformation lemma. 
Then in Section~\ref{sect:criticality} we use the monotonicity trick to prove that the minimax levels are indeed critical levels, provided that the minimax level function is differentiable at~$a$, proving Theorem~\ref{thm:existence below m}. 
In the final Section~\ref{sect:higher frequency}, we describe the reduction process and prove Theorem~\ref{thm:existence (zeta,sqrt(zeta^2+m^2)}; as the strategy is similar, we only outline the arguments and explain the necessary differences.

\section{Preliminaries}\label{sect:prelim}

Here we collect some preliminary materials for the work, including the reduction of the equation, the spectral properties of the Dirac operators, the working spaces and the variational structures.

\subsection{The gamma matrices, spinors and Dirac operators}

This part is mainly to fix the notation convention.
The matrix~$\gamma^0$ takes the form
\begin{align}
    \gamma^0= \begin{pmatrix} I_2 & 0 \\ 0 & -I_2\end{pmatrix}
    =\begin{pmatrix}
        1 & & &  \\ & 1 & & \\ & & -1 & \\ & &  & -1
    \end{pmatrix}
\end{align}
and induces a decomposition of the spinors into~$\pm1$ eigenspaces of~$\gamma^0$.
Moreover, we will write 
\begin{align}
    \psi =\begin{pmatrix} \psi^1 \\ \psi^2 \\ \psi^3 \\ \psi^4\end{pmatrix} 
    =\begin{pmatrix} \psi_{\up} \\ \psi_{\down} \end{pmatrix}, 
    \qquad \text{ with } \quad 
    \psi_{\up} =\begin{pmatrix} \psi^1 \\ \psi^2\end{pmatrix}, \quad 
    \psi_{\down} = \begin{pmatrix} \psi^3 \\ \psi^4 \end{pmatrix}. 
\end{align}
As for the other coefficients, we write
\begin{align}
    {\sigma^1} = \left( {\begin{array}{*{20}{c}}
			{0}&1 \\
			1&{0}
	\end{array}} \right),\;{\sigma^2} = \left( {\begin{array}{*{20}{c}}
			{0}&{ - i} \\
			i&{0}
	\end{array}} \right),\;{\sigma^3} = \left( {\begin{array}{*{20}{c}}
			1&{0} \\
			{0}&{ - 1}
	\end{array}} \right)
\end{align}
for the Pauli matrices, and the gamma matrices are
\begin{align}
    {\gamma^k} = \left( {\begin{array}{*{20}{c}}
			{0}&{{\sigma^k}} \\
			{{-\sigma^k}}&{0}
	\end{array}} \right),\quad\text{for}\quad k= 1, 2, 3.
\end{align}
Note that they satisfy the following Clifford relations: for~$j,k\in\braces{1,2,3}$,
\begin{align}
    \sigma^j\sigma^k+\sigma^k\sigma^j= 2\delta^{jk}I_2, & &
    \gamma^j\gamma^k + \gamma^k\gamma^j= -2\delta^{jk}I_4.
\end{align}
Moreover,
\begin{align}
    \gamma^0\gamma^k + \gamma^k \gamma^0 =0, & &
    (\gamma^0)^2=I_4.
\end{align}
For a nonlinearity~$F$ that is invariant under phase rotation and independent of time, the equation~\eqref{eq:NDE-spacetime} on a spinor of the form~\eqref{eq:ansatz} takes the form 
\begin{align}
    a e^{-iax^0} \gamma^0\psi +  e^{-iax^0}\sum_{j=1}^3 i\gamma^j\p_j\psi - m e^{-iax^0}\psi + e^{-iax^0}\gamma^0\p_\psi F(x,\psi)=0, 
\end{align}
which is equivalent to~\eqref{eq:NDE-spatial}.
We write
\begin{align}
    \D=\sum_{j=1}^3 -i\gamma^0 \gamma^j\p_j
\end{align}
for the massless Dirac operator and 
\begin{align}
    \pD=\D + m\gamma^0
\end{align}
for the massive Dirac operator with mass~$m>0$.
These are operators on spinors defined on~$\R^3$. 

\ 

For simplicity we consider a product torus arising in the following way, as in~\cite{WZ2026Stationary}. 
Let~$\Gamma(\ell_1,\ell_2,\ell_3)=\ell_1\mathbb{Z} \times \ell_2\mathbb{Z} \times \ell_3\mathbb{Z}$ be a product lattice of rank three in~$\R^3$, whose dual lattice is 
\begin{align}
    \Gamma(\ell_1,\ell_2,\ell_3)^*=\frac{1}{\ell_1}\bZ\times \frac{1}{\ell_2}\bZ \times \frac{1}{\ell_3}\bZ.
\end{align}
The periodic functions and spinors can be viewed as defined on the torus
\begin{align}
    \T^3\coloneqq \faktor{\R^3}{\Gamma(\ell_1,\ell_2,\ell_3)} 
    = \sph^1\parenthesis{\frac{\ell_1}{2\pi}} 
    \times \sph^1\parenthesis{\frac{\ell_2}{2\pi}}
    \times \sph^1\parenthesis{\frac{\ell_3}{2\pi}},
\end{align}
where~$\sph^1(r)$ denotes the standard circle with radius~$r>0$.
This is not the most general case, but it has the advantage of being explicit in calculations. 
%Without loss of generality, we assume~$0<\ell_1\leq \ell_2 \leq \ell_3 <+\infty$.

We will work with spinors which are~$\C^4$-valued functions on~$\T^3$.
This amounts to considering the trivial spin structure on~$\T^3$ and a double of the trivial spinor bundle, namely 
\begin{align}
    \Sigma \T^3 \oplus\Sigma \T^3=(\T^3\times \C^2)\oplus (\T^3\times\C^2)=\T^3\times \C^4. 
\end{align}
The intrinsic Dirac operator on~$\mathbb{T}^3$ equipped with the trivial spin structure is denoted as 
\begin{align}
    \pd_{\T^3}=\sum_{k=1}^3 -i\sigma^k \p_k = -i\sigma\cdot \nabla. 
\end{align}
The operators~$\D$ and~$\pD$ also reduce to spinors on~$\T^3$, and the reduced operators will be denoted by~$\D_{\T^3}$ and~$\pD_{\T^3}$, respectively. 
Then 
\begin{align}
    \D_{\T^3} = \begin{pmatrix} 0 & \pd_{\T^3} \\ \pd_{\T^3} & 0 \end{pmatrix}
\end{align}
and~$\D$ is unitarily equivalent to~$\pd_{\T^3}\oplus \pd_{\T^3}$. 
The spectrum of~$\pd_{\T^3}$ is explicitly computed in~\cite{Friedrich1984zur,Ginoux2009Dirac}, and the spectra of Dirac operators~$\D_{\T^3}$ and~$\pD_{\T^3}$ are computed in~\cite{WZ2026Stationary}.

\begin{lemma}\label{lemma:spectrum D}
    Let~$\mathbb{T}^3=\faktor{\R^3}{\Gamma(\ell_1,\ell_2,\ell_3)}$ be equipped with the trivial spin structure, and let~$\D_{\T^3}, \pD_{\T^3}$ be defined as above.  
    \begin{itemize}
        \item[(i)] The spectrum of~$\D_{\T^3}$ is 
        \begin{align}
            \Spect(\D_{\T^3})= \Spect(\pd_{\T^3})
            =\braces{\pm 2\pi |\zeta^*| \mid \zeta^*\in \Gamma(\ell_1,\ell_2,\ell_3)^*\subset\R^3}
        \end{align}
        and for each~$\lambda\in \Spect(\pd_{\T^3})$,~$\Mtp(\D_{\T^3};\lambda)= 2\Mtp(\pd_{\T^3};\lambda)$.

        \item[(ii)] The spectrum of~$\pD_{\T^3}$ is given by
    \begin{align}
        \Spect(\pD_{\T^3})
        =\braces{\pm\sqrt{\mu^2+ m^2} \; \mid \; \mu\in\Spect(\D_{\T^3})}
    \end{align}
    with multiplicities
    \begin{align}
        \Mtp&(\pD_{\T^3}; \sqrt{\mu^2+m^2})= \Mtp(\pD_{\T^3}; -\sqrt{\mu^2+m^2}) = \Mtp(\D_{\T^3}; \mu),\quad \mbox{ for } \mu\neq 0, \\
        \Mtp&(\pD_{\T^3};m)=\Mtp(\pD_{\T^3};-m)=\frac{1}{2}\Mtp(\D_{\T^3};0)=2.
    \end{align}
    \end{itemize}
\end{lemma}

\subsection{The working space and the variational framework}

The natural working space for spinors and Dirac operators is~$H^{\frac{1}{2}}$, which can be defined using either the Fourier transform or the spectral measures; these definitions are equivalent. 
Here we sketch the latter approach. 

In the space~$L^2(\T^3,\C^4)$, the operator~$\pD_{\T^3}$ is densely defined.
We can associate to it a spectral measure 
\begin{align}
    \tau\colon \mathcal{B}(\R)\to \proj(L^2(\T^3;\C^4))
\end{align}
such that  
\begin{align}
    \pD_{\T^3} = \int_{\R} \lambda \dd\tau(\lambda). 
\end{align}
For each~$s\geq 0$, we can define the fractional powers~$|\pD_{\T^3}|^s$ by 
\begin{align}
    |\pD_{\T^3}|^s = \int_{\R} |\lambda|^s \dd\tau(\lambda)
\end{align}
whose domain is the space
\begin{align}
    \Dom(|\pD_{\T^3}|^s)
    =&\braces{ \psi\in L^2(\T^3,\C^4) \mid \int_\R |\lambda|^{2s} \dd\Abracket{\tau(\lambda)\psi,\psi } <+\infty}  \\
    =&H^{s}(\mathbb{T}^3;\C^4) 
    =H^s(\T^3;\Sigma\T^3\oplus\Sigma\T^3).
\end{align}
For~$s=0$,~$H^0(\T^3;\C^4)=L^2(\T^3;\C^4)$, and for~$s=1$,~$|\pD_{\T^3}|$ is the absolute value operator of~$\pD_{\T^3}$.  
The dual space of~$H^{s}(\T^3,\C^4)$ is denoted by~$H^{-s}(\T^3,\C^4)$ as usual.

For~$s=\frac{1}{2}$, we get the space~$H^{\frac{1}{2}}(\T^3;\C^4)$. 
It is a Hilbert space, characterized by 
\begin{align}
    H^{\frac{1}{2}}(\T^3,\C^4)
    =\braces{\psi\in L^2(\T^3,\C^4) \; \mid \; \|\psi\|_{H^{\frac{1}{2}}} \equiv \parenthesis{ \|\psi\|_{L^2}^2 + \| |\pD_{\T^3}|^{\frac{1}{2}} \psi \|_{L^2}^2 }^{\frac{1}{2}} <+\infty  }. 
\end{align}
Since~$m>0$, the following inner product 
\begin{align}
   \llangle \psi,\phi \rrangle_{H^{1/2}} \coloneqq \int_{\T^3}\Abracket{ |\pD_{\T^3}|^{\frac{1}{2}}\psi, |\pD_{\T^3}|^{\frac{1}{2}}\phi } \dv_{\T^3}
\end{align}
is equivalent to the standard inner product in~$H^{\frac{1}{2}}(\T^3;\C^4)$. 
The norm corresponding to this equivalent inner product will be denoted as
\begin{align}
    \tnorm{\psi}_{H^{\frac{1}{2}}(\T^3,\C^4)}\coloneqq \| |\pD_{\T^3}|^{\frac{1}{2}}\psi\|_{L^2(\T^3,\C^4)}
\end{align}
which is also equivalent to the standard norm~$\|\psi\|_{H^{\frac{1}{2}}}$. 

\ 

Let~$H^{\frac{1}{2},+}$ and~$H^{\frac{1}{2},-}$ denote the subspaces spanned by eigenspinors of positive and negative eigenvalues of~$\pD_{\T^3}$, respectively, i.e.,
\begin{align}
    H^{\frac{1}{2},+}\coloneqq \overline{ \bigoplus_{\mu>0} \Eigen(\pD_{\T^3};\mu) }^{H^{\frac{1}{2}}}, \quad 
    H^{\frac{1}{2},-}\coloneqq \overline{ \bigoplus_{\mu<0} \Eigen(\pD_{\T^3};\mu) }^{H^{\frac{1}{2}}}, 
\end{align}
with~$P^\pm$ the orthogonal projections onto these subspaces.
Then, 
\begin{align}
    \psi=P^+\psi  + P^-\psi  \equiv \psi^+ + \psi^- \in H^{\frac{1}{2},+}\oplus H^{\frac{1}{2},-}=H^{\frac{1}{2}}, 
\end{align}
and the operators above can be expressed as
\begin{align}
    \pD_{\T^3}=&\pD_{\T^3}(P^+ + P^-) = \pD_{\T^3} P^+ + \pD_{\T^3} P^-,  \\
    |\pD_{\T^3}|=& \pD_{\T^3} P^+ - \pD_{\T^3} P^-. 
\end{align}
For each~$n\geq 1$, choose the positive eigenvalues~\(0 < \mu_1 \le \mu_2 \le \cdots \le \mu_n\le \cdots\) (where~\(\mu_j\) may be equal, counted with algebraic multiplicity). Let~\(\{\phi_k\}_{k=1}^\infty\) be the corresponding orthonormal eigenfunctions, i.e.,
\begin{align}
    \mathbf{D}_{\mathbb{T}^3} \phi_k = \mu_k \phi_k, \quad \langle \phi_i, \phi_j \rangle = \delta_{ij}.
\end{align}
Then we define the~\(n\)-dimensional space~\(H_n^{\frac{1}{2}, +}\) as the span of the first~\(n\) positive eigenfunctions:
\begin{align}
    H_n^{\frac{1}{2}, +} := \mathrm{span}\{\phi_1, \phi_2, \dots, \phi_n\} = \left\{ \sum_{k=1}^n c_k \phi_k \;\middle|\; c_k \in \mathbb{C} \right\}.
\end{align}
By construction,~\(\dim H_n^{\frac{1}{2}, +} = n\).
For the negative eigenvalues~\(0 > -\mu_1 \ge -\mu_2 \ge \cdots \ge -\mu_n\ge \cdots\), we take the corresponding orthonormal eigenfunctions~\(\{\phi_{-k}\}_{k=1}^\infty\) such that
\begin{align}
    \mathbf{D}_{\mathbb{T}^3} \phi_{-k} = -\mu_k \phi_{-k}, \quad \langle \phi_{-i}, \phi_{-j} \rangle = \delta_{ij}.
\end{align}
We can similarly define
\begin{align}
    H_n^{\frac{1}{2}, -} := \mathrm{span}\{\phi_{-1}, \phi_{-2}, \dots, \phi_{-n}\} = \left\{ \sum_{k=1}^n c_k \phi_{-k} \;\middle|\; c_k \in \mathbb{C} \right\}.
\end{align}
Together with the negative eigenspaces, the finite-dimensional truncated space~\(H_{n}^\frac{1}{2}\) can be decomposed as the direct sum of the positive and negative finite-dimensional spaces:
\begin{align}
    H_{n}^\frac{1}{2} := H_n^{\frac{1}{2},+} \oplus H_n^{\frac{1}{2},-} = \left\{ \sum_{k=1}^n c_k \phi_k \;\middle|\; c_k \in \mathbb{C} \right\} \oplus \left\{ \sum_{k=1}^n c_k \phi_{-k} \;\middle|\; c_k \in \mathbb{C} \right\}.
\end{align}
Let~\(P_{n}\),~\(P_n^+\), and~\(P_n^-\) be the orthogonal projections onto~\(H_{n}^{\frac{1}{2}}\),~\(H_n^{\frac{1}{2},+}\), and~\(H_n^{\frac{1}{2},-}\), respectively. We have
\begin{align}
    P_{n} = P_n^+ + P_n^-,\quad P_{n} (P^+-P^-) = (P^+-P^-) P_{n}, \quad \text{and} \quad P_{n} \psi \to \psi \quad \text{in } H^\frac{1}{2} .
\end{align}
For~\(\psi \in H_{n}^{\frac{1}{2}}\), we also have
\begin{align}
m\|\psi\|_2^2 \le \tnorm{\psi}_{H^{1/2}}^2 \le \mu_n \|\psi\|_2^2.
\end{align}

Note that if~$\psi \in  H^{\frac{1}{2}}(\T^3;\C^4)$, then~$\pD_{\T^3}\psi\in H^{-\frac{1}{2}}(\T^3;\C^4)$ need not be an~$L^2$ spinor. 
We use the convention that 
\begin{align}
    \int_{\T^3}\Abracket{\pD_{\T^3}\varphi,\varphi}\dv_{\T^3}
    \coloneqq 
    \Abracket{\pD_{\T^3}\varphi,\varphi}_{H^{-1/2}\times H^{1/2}}\in \R. 
\end{align}
In terms of the above decompositions, we have 
\begin{align}
    \int_{\T^3}\Abracket{\pD_{\T^3}\varphi,\varphi}\dv_{\T^3}
    = & 
    \Abracket{|\pD_{\T^3}|P^+\varphi - |\pD_{\T^3}|P^-\varphi ,\varphi}_{H^{-1/2}\times H^{1/2}} \\
    =&\| |\pD_{\T^3}|^{\frac{1}{2}}P^+\varphi\|_{L^2}^2 
     - \| |\pD_{\T^3}|^{\frac{1}{2}}P^-\varphi\|_{L^2}^2
\end{align}
and 
\begin{align}
    \tnorm{\varphi}_{H^{\frac{1}{2}}}^2 = \| |\pD_{\T^3}|^{\frac{1}{2}}\varphi \|_{L^2}^2 
    =&\| |\pD_{\T^3}|^{\frac{1}{2}}P^+\varphi\|_{L^2}^2 
     + \| |\pD_{\T^3}|^{\frac{1}{2}}P^-\varphi\|_{L^2}^2 \\
     =& \Abracket{|\pD_{\T^3}|P^+\varphi +|\pD_{\T^3}|P^-\varphi ,\varphi}_{H^{-1/2}\times H^{1/2}} \\
     \equiv & \int_{\T^3}\Abracket{|\pD_{\T^3}|\varphi,\varphi}\dv_{\T^3}
\end{align}
where the last integral is again understood in the sense of the duality pairing. 

\ 

On the space~$H^{\frac{1}{2}}(\T^3;\C^4)$ we consider the functional 
\begin{align}
    J_a(\psi)
    =&\int_{\T^3} \frac{1}{2}\Abracket{\pD\psi,\psi}-\frac{a}{2}|\psi|^2 -F(x,\psi)\dv \\
    =&\frac{1}{2}\parenthesis{\tnorm{\psi^+}_{H^{1/2}}^2 - \tnorm{\psi^-}_{H^{1/2}}^2} -\frac{a}{2}\|\psi\|_{L^2}^2 - \int_{\T^3} F(x,\psi(x)) \dv(x), 
\end{align}
where~$a>0$ is the frequency parameter in the ansatz~\eqref{eq:ansatz}. 
This functional~$J_a\colon H^{\frac{1}{2}}(\T^3;\C^4)\to \R$ is only~$C^1$ but in general not~$C^2$, due to (F2). 
Moreover, 
\begin{align}
    \dd J_a (\psi)[\phi]
    =\int_{\T^3}\Abracket{\pD_{\T^3}\psi -a\psi -\p_\psi F(x,\psi), \phi}\dv_{\T^3},
\end{align}
so we have 
\begin{align}
    \dd J_a(\psi) = \pD_{\T^3}\psi -a\psi -\p_\psi F(x,\psi) \in H^{-\frac{1}{2}}(\T^3;\C^4)
\end{align}
and with respect to the inner product~$\llangle\cdot ,\cdot \rrangle$, 
\begin{align}
    \nabla J_a(\psi)
    = |\pD_{\T^3}|^{-1} \dd J_a(\psi) 
    =(P^+ -P^-)\psi -a |\pD_{\T^3}|^{-1}\psi - |\pD_{\T^3}|^{-1}\p_\psi F (x,\psi).
\end{align}
Here we define $K_a(\psi)=(P^+ -P^-)\psi-  \nabla J_a(\psi)$.
In particular,~$\dd J_a(\psi)=0$ iff~$\psi$ is a solution of~\eqref{eq:NDE-spatial}.
We will write 
\begin{align}
    \nabla F(x,\psi) \equiv |\pD_{\T^3}|^{-1}\p_\psi F (x,\psi),
\end{align}
which is the gradient of the Nemitsykii operator. 
As the composition of a compact operator and a bounded operator, this is a compact operator on~$H^{\frac{1}{2}}(\T^3;\C^4)$. 
Unfortunately, this map is in general only continuous, so uniqueness of the associated flow is not guaranteed. We therefore seek a locally Lipschitz compact approximation of this map.

\begin{lemma}\label{lemma:approximation2}
Let~\(Y, Z\) be real Hilbert spaces, and let~\(K : Y \to Z\) be continuous and compact. 
For every~\(\eps > 0\), there exists a locally Lipschitz compact mapping~\(\tilde{K}\colon Y\to Z\) that satisfies
\begin{align}
    \sup_Y \|\tilde{K} - K\|_Z \leq \eps.  
\end{align}
\end{lemma}

\begin{proof}
    For~$n\in \mathbb{N}$, let~$B_n=\{y\in Y|\|y\|_Y\le n\}$. 
    Since~$K$ is compact,~$\overline{K(B_n)}$ is relatively compact. We may therefore choose a finite~\(\varepsilon\)-net~$\{z_{n,1},\cdots,z_{n,m_n}\}$. Next, we use these finite nets to build an open cover of~\(Y\) that is locally finite. Define
\begin{align}
    U_{n,j}
=
\{ y : n-2 < \|y\|_Y < n+2,\ \|K(y)-z_{n,j}\| < \varepsilon \},
\end{align}
\begin{align}
    w_{n,j}(y)
=
\min\{1,\operatorname{dist}_Y(y,Y\setminus U_{n,j})\},
\qquad
\tilde{K}(y)
=
\frac{\sum_{n,j} w_{n,j}(y)z_{n,j}}
{\sum_{n,j} w_{n,j}(y)}.
\end{align}
 Therefore, for each fixed~\(y\), the sum~\(\sum_{n,j} w_{n,j}(y)\) is well-defined, finite, and strictly positive. 
 Since~$w_{n,j}$ is Lipschitz, it follows that~$\tilde{K}$ is locally Lipschitz. For~$y\in U_{n,j}$, we have 
\begin{align}
   \|\tilde{K}(y)-K(y)\|_Z\le \frac{\sum_{n,j} w_{n,j}(y)\|z_{n,j}-K(y)\|_Z}
{\sum_{n,j} w_{n,j}(y)}\le \eps. 
\end{align}
For a bounded ball~\(B_{n_0}\), only finitely many sets~\(U_{n,j}\) intersect~\(B_{n_0}\). Let 
\begin{align}
    \Lambda=\{(n,j): U_{n,j}\cap B_{n_0}\neq\emptyset\},\qquad N=|\Lambda|<\infty.
\end{align}
Then for every~\(y\in B_{n_0}\), if~\(w_{n,j}(y)>0\), we must have~\(y\in U_{n,j}\), hence~\((n,j)\in \Lambda\). Therefore, in the sum~\(\sum_{n,j}w_{n,j}(y)\), at most~\(N\) terms are nonzero. Thus~\(\tilde{K}(y)\) is a convex combination of the corresponding~\(z_{n,j}\), so that 
\begin{align}
    \tilde{K}(B_{n_0})
\subseteq
\operatorname{conv}\{z_{n,j}:(n,j)\in \Lambda\}.
\end{align}
This convex hull is compact, bounded, and lies in a finite-dimensional subspace. Hence \(\tilde{K}\) is compact.
\end{proof}

We also recall some local estimates from~\cite{WZ2026Stationary}. 

\begin{lemma}\label{lemma:local control}
    For any~$\mu \in  (0,m)$ and any~$N\in\braces{1,2,3,4}$, there exists a real~$N$-dimensional space~$\mathscr{E}_N\subset H^{\frac{1}{2},+}$ and a positive number~$R=R(\mu)>0$ such that for any~$\psi\in H^{\frac{1}{2}}$,
       \begin{multline}
         \parenthesis{ \tnorm{P^-\psi}_{H^{1/2}}\leq R, \; \mbox{ and }\;  P^+\psi\in\mathscr{E}_N, \, \tnorm{P^+\psi}_{H^{1/2}}=R }\\
        \quad \Longrightarrow  \quad 
        \quad \int_{\mathbb{T}^3} \frac{1}{2}\Abracket{\psi,\pD\psi}-F(x,\psi)\dv \leq \int_{\mathbb{T}^3} \frac{\mu}{2}|\psi|^2 \dv.
    \end{multline}
\end{lemma}
Note that in~\cite{WZ2026Stationary} it was stated for~$F_\eps$ with~$\eps\in [0,1]$, which also holds for the unperturbed case~$\eps=0$. 

In the above lemma, take~$N=1$ and~$\mathscr{E}_1=\Span(e)$, where~$e\in \ker(\pD_{\mathbb{T}^3}-m)$ with~$\tnorm{e}_{H^{{1}/{2}}}=1$, and set 
\begin{align}
    \mathscr{C}(R)
    \coloneqq \braces{\psi= \psi^- + \lambda e\in H^{\frac{1}{2}}(\mathbb{T}^3,\C^4) \mid  \psi^-\in H^{\frac{1}{2},-}, \; \tnorm{\psi^-}_{H^{1/2}}\leq R, \; \lambda \in [0,R]}, 
\end{align}
where~\(\partial \mathscr{C}(R)\) is the relative boundary in~\(H^{\frac{1}{2},-} \oplus \mathbb{R}e\).
For~$r\in (0,R)$, the sphere in~$H^{\frac{1}{2},+}$ with radius~$r$ is denoted by
\begin{align}
    \mathscr{S}^+(r)\coloneqq \braces{\psi\in H^{\frac{1}{2},+} \; \mid \; \tnorm{\psi}_{H^{{1}/{2}}}=r }.
\end{align}
Consider a closed subinterval~$[a_-,a_+]\subset (0,m)$ and take~$\mu=a_-$ in Lemma~\ref{lemma:local control} to obtain a radius~$R=R(a_-)>0$ such that the conclusion in Lemma~\ref{lemma:local control} holds. 

\begin{lemma}\label{lemma:level separation}
There exist~$r \in (0, R(a_-))$ and~$c_* > 0$, depending on the interval~$[a_-,a_+]$,  such that for all~$a \in [a_-,a_+]$ there hold
\begin{enumerate}
    \item[(i)] $J_a|_{\mathscr{S}^+(r)} \ge c_*$,
    \item[(ii)] $J_a|_{\p\mathscr{C}(R)}\leq 0$,
    \item [(iii)]$\sup\limits_{\mathscr{C}(R)} J_a \le \frac{m - a}{2m} R^2$.
\end{enumerate}
\end{lemma}
The proofs of Lemma~\ref{lemma:local control} and Lemma~\ref{lemma:level separation} are essentially the same as those in~\cite{WZ2026Stationary}, with the perturbation terms removed.
Note that in Lemma~\ref{lemma:level separation} we need~$a\in (0,m)$ to obtain a candidate for a local linking structure. 
To verify that~$\p\mathscr{C}(R)$ and~$\mathscr{S}^+(r)$ are links, we need to specify a deformation class and show that the deformations of~$\mathscr{C}(R)$ always intersect~$\mathscr{S}^+(r)$. 

\section{Pohozaev--Palais--Smale conditions}\label{sect:PPS}

Before we start to choose a deformation class and define the min-max levels, we should check the compactness properties possessed by the functional. 
Unfortunately, the functional~$J_a$ does not satisfy the Palais--Smale condition in general, as the following example shows. 
\begin{eg}\label{example 1}
    Consider the nonlinearity~$F(\psi)=|\bar{\psi}\psi|^\nu$ for some~$\nu\in (1,\frac{3}{2})$.
Assume that~$a\ell_3=2k\pi$ for some~$k\in \mathbb{Z}$.
    For~$\eps \in (0,m)$, we denote
    \begin{align}
        \lambda_\eps\equiv \sqrt{a^2+ \eps^2}, & & 
        \rho_\eps\equiv \parenthesis{\frac{m-\eps}{2\nu}}^{\frac{1}{\nu-1}}
    \end{align}
    and 
    \begin{align}
        w_\eps= \begin{pmatrix}
            \sqrt{\frac{\lambda_\eps + \eps}{2\lambda_\eps}} \\
            0 \\
            \sqrt{\frac{\lambda_\eps - \eps}{2\lambda_\eps}} \\
            0
            \end{pmatrix},
            & &  
           ~\psi_\eps(x)=\sqrt{\frac{\rho_\eps\lambda_\eps}{\eps}} e^{iax_3}w_\eps,~a\ell_3=2k\pi.
    \end{align}
    Then~$w_\eps$ is a constant unit spinor satisfying 
    \begin{align}
       (a\gamma^0\gamma^3+\eps\gamma^0)w_\eps=\lambda_\eps w_\eps,
        & & 
        \Abracket{\gamma^0w_\eps,w_\eps}=\frac{\eps}{\lambda_\eps}
    \end{align}
   Consequently,~$\bar\psi_\varepsilon\psi_\varepsilon
	=
\rho_\varepsilon
	>0$. 
By Lemma~\ref{lemma:spectrum D}, we have ~$|\pD_{\T^3}|\psi_\eps=\sqrt{a^2+m^2}\psi_\eps$, so
\begin{align}
\tnorm{\psi_\eps}_{H^{1/2}}^2
=
|\mathbb{T}^3|\sqrt{a^2+m^2}\frac{\rho_\eps\lambda_\eps}{\eps}
=
|\mathbb{T}^3|\sqrt{a^2+m^2}(\frac{m-\eps}{2\nu})^\frac{1}{\nu-1}\frac{\sqrt{a^2+\eps^2}}{\eps}
\xrightarrow{\eps\to 0^+}\infty.
\end{align}
To verify the Palais–Smale estimates as \(\varepsilon\downarrow0\), we compute the derivative of \(J_a\) at \(\psi_\varepsilon\).
\begin{equation}
    dJ_a(\psi_\eps) = (\pD_{\T^3} - a)\psi_\eps - \partial_\psi F(\psi_\eps) = (\lambda_\eps - a)\psi_\eps.
\end{equation}
Consequently, the norm of the derivative satisfies
\begin{align}
    \tnorm{dJ_a(\psi_\eps)}_{H^{-1/2}}^2 &= (\lambda_\eps - a)^2\frac{|\mathbb{T}^3|}{\sqrt{m^2+a^2}} \frac{\rho_\eps\lambda_\eps}{\eps} \\
    &=  \frac{|\mathbb{T}^3|}{\sqrt{m^2+a^2}} (\frac{m-\eps}{2\nu})^\frac{1}{\nu-1}(\sqrt{a^2+\eps^2} - a)^2\frac{\sqrt{a^2+\eps^2}}{\eps}\xrightarrow{\eps\to 0^+}0.
\end{align}
More strongly,
\begin{align}
    \tnorm{\psi_\eps}_{H^{1/2}} \tnorm{dJ_a(\psi_\eps)}_{H^{-1/2}} = |\mathbb{T}^3|(\lambda_\eps - a)\frac{\rho_\eps\lambda_\eps}{\eps} \xrightarrow{\eps\to 0^+}0.
\end{align}
Next, we verify the energy convergence. By homogeneity, 
\begin{align}
    2J_a(\psi_\eps) - dJ_a(\psi_\eps)[\psi_\eps] = 2(\nu - 1)|\mathbb{T}^3|\rho_\eps^\nu.
\end{align}
Thus 
\begin{align}
    J_a(\psi_\eps) = (\nu - 1)|\mathbb{T}^3| \rho_\eps^\nu + \frac{|\mathbb{T}^3|}{2}(\lambda_\eps - a)\frac{\rho_\eps\lambda_\eps}{\eps} \xrightarrow{\eps\to 0^+} c := (\nu - 1)|\mathbb{T}^3| \left(\frac{m}{2\nu}\right)^{\nu/(\nu-1)} > 0.
\end{align}
Hence, we can choose~\(\eps_n \downarrow 0\) such that 
\begin{align}
    J_a(\psi_{\eps_n}) \to c > 0, \quad \tnorm{dJ_a(\psi_{\eps_n})}_{H^{-1/2}} \to 0, \quad \text{and} \quad \tnorm{\psi_{\eps_n}}_{H^{1/2}} \to \infty.
\end{align}
Specifically, we find that 
\begin{align}
\|\psi_{\eps}\|_2^2=\frac{|\mathbb{T}^3|\rho_\eps\lambda_\eps}{\eps}.
\end{align}
Hence, we observe that the~\(L^2\)-boundedness of~\(\psi_\eps\) is indispensable to a certain extent.
\end{eg}

Note that in the example above the~$L^2$ norms are not uniformly bounded.
As already mentioned in the introduction, we will employ the monotonicity in the frequency~$a$. 
This will produce a Palais--Smale sequence with uniformly bounded~$L^2$-norms. 
We thus wonder whether an~$L^2$-bounded Palais--Smale sequence is also~$H^{\frac{1}{2}}$-bounded.

For the nonlinearities~$F$ satisfying (F0-5), this is again not clear. 
Actually the answer is yes provided~$\beta>\frac{7}{2}$, which is a little different from (F5) where it is only assumed that~$\beta>3$.

\begin{lemma}\label{PS condition for beta>7/2}
 Assume~\(\beta > \frac{7}{2}\). Let~\(\{\psi_n\}\) be an~\(L^2\)-bounded Palais-Smale sequence for~\(J_a\) at level~\(c\). Then~\(\{\psi_n\}\) possesses a strongly convergent subsequence in~\(H^{\frac{1}{2}}\).
\end{lemma}

\begin{proof}
    By (F3), we have
    \begin{align}
        2J_a(\psi_n)-dJ_a(\psi_n)[\psi_n]
        =
        \int_{\mathbb{T}^3}(\partial_\psi F(x,\psi_n)[\psi_n]-2F(x,\psi_n))\dd x
        \ge 
        (\alpha_1-2)\int_{\mathbb{T}^3}F(x,\psi_n)\dd x,
    \end{align}
which means
\begin{align}\label{intF estimate}
\int_{\mathbb{T}^3}F(x,\psi_n)dx\le\frac{2J_a(\psi_n)}{\alpha_1-2} -\frac{dJ_a(\psi_n)[\psi_n]}{\alpha_1-2}\le \frac{2\sup_n J_a(\psi_n)}{\alpha_1-2} +\frac{1}{\alpha_1-2}\tnorm{\psi_n}_{H^{1/2}}\tnorm{dJ_a(\psi_n)}_{H^{-1/2}}.
\end{align}

Testing the derivative~\(dJ_a(\psi_n)\) with~\((P^+ - P^-)\psi_n\), we obtain
\begin{align}
    dJ_a(\psi_n)[(P^+ - & P^-)\psi_n] 
    = \int_{\T^3}\Abracket{\pD_{\T^3}\psi_n -a\psi_n -\p_\psi F(x,\psi_n), (P^+ - P^-)\psi_n}\\
&=\tnorm{\psi_n}_{H^{1/2}}^2-a\int_{\T^3}\Abracket{\psi_n,(P^+-P^-)\psi_n}-\int_{\T^3}\Abracket{\p_\psi F(x,\psi_n),(P^+-P^-)\psi_n}.
\end{align}
The left hand side can be estimated by 
\begin{align}
    |dJ_a(\psi_n)[(P^+ - P^-)\psi_n]|
    \le 
    \tnorm{(P^+ - P^-)\psi_n}_{H^{1/2}}\tnorm{dJ_a(\psi_n)}_{H^{-1/2}}
    =
    \tnorm{\psi_n}_{H^{1/2}}\tnorm{dJ_a(\psi_n)}_{H^{-1/2}}.
\end{align}
For the right hand side we estimate each term separately. 
By H\"older's inequality,
\begin{align}
     |\int_{\mathbb{T}^3} \Abracket{\psi_n, (P^+ - P^-)\psi_n }|
     \le
     \|\psi_n\|_2\|(P^+ - P^-)\psi_n\|_2=\|\psi_n\|_2^2
     \le
     \sup_n\|\psi_n\|_2^2. 
\end{align}
By (F5), we get 
\begin{align}
      |\int_{\mathbb{T}^3} \Abracket{\partial_\psi F(x, \psi_n), (P^+ - P^-)\psi_n }|
      \le
      \int_{\mathbb{T}^3} A_5 (1 + F(x, \psi_n)^{1/\beta})|\psi_n||(P^+-P^-)\psi_n|.
\end{align}
In view of equation \eqref{intF estimate}, taking~$\beta$ and~$q$ satisfying~\(\frac{1}{\beta} + \frac{2}{q} = 1\), we obtain
\begin{align}
    \int_{\mathbb{T}^3} F(x, \psi_n)^{1/\beta} |\psi_n| |(P^+-P^-)\psi_n| 
    \le 
    (\int_{\mathbb{T}^3}F(x,\psi_n)dx)^{1/\beta} \|\psi_n\|_{q} \|(P^+-P^-)\psi_n\|_{q}.
\end{align}
Since~\(\beta > 3\), it follows that~\(2 < q < 3\). Applying the~\(L^2-L^3\) interpolation, and then using the Sobolev embedding~\(H^{1/2} \hookrightarrow L^3\), we obtain
\begin{align}
    \|\psi_n\|_{q} \|(P^+-P^-)\psi_n\|_{q} 
    &\le \|\psi_n\|_2^{1-\theta}\|\psi_n\|_3^\theta\|(P^+-P^-)\psi_n\|_2^{1-\theta}\|(P^+-P^-)\psi_n\|_3^\theta\\
    &\le C\|\psi_n\|_2^{2(1-\theta)}\tnorm{\psi_n}_{H^{1/2}}^\theta\tnorm{(P^+-P^-)\psi_n}_{H^{1/2}}^\theta\\
    &=C\|\psi_n\|_2^{2(1-\theta)}\tnorm{\psi_n}_{H^{1/2}}^{2\theta},
\end{align}
where~$\frac{1}{q}=\frac{1-\theta}{2}+\frac{\theta}{3}$, namely~$\theta=\frac{3}{\beta}<1$.

After all, we obtain
\begin{align}\label{eq:bounded estimate}
    \tnorm{\psi_n}_{H^{1/2}}^2
    \le C(1+\tnorm{\psi_n}_{H^{1/2}}+\tnorm{\psi_n}_{H^{1/2}}^{7/\beta}),
\end{align}
where $C=C(\alpha_1,A_5,m,\beta,\sup_n\|\psi_n\|_2,\sup_n|J_a(\psi_n)|)$ is independent of~$n$.

This explains the reason for~$\beta>\frac{7}{2}$: in this case we have~$\frac{7}{\beta}<2$ and we can get the boundedness of~$\tnorm{\psi_k}_{H^{1/2}}$. 
Indeed, if there were a subsequence~\(\{\psi_{n_k}\}\) such that~\(\tnorm{\psi_{n_k}}_{H^{1/2}} \to \infty\), then by dividing both sides of~\eqref{eq:bounded estimate} by~\(\tnorm{\psi_{n_k}}_{H^{1/2}}^2\), we would have 
\begin{align}
    \frac{1}{C} \le \frac{1}{\tnorm{\psi_{n_k}}_{H^{1/2}}^2} +  \tnorm{\psi_{n_k}}_{H^{1/2}}^{\frac{7}{\beta} - 2} + \frac{1}{\tnorm{\psi_{n_k}}_{H^{1/2}}},
\end{align}
which is a contradiction since the right-hand side tends to 0 as~\(n \to \infty\). 
Therefore,~\(\tnorm{\psi_{n}}_{H^{1/2}}\) is uniformly bounded, i.e.,
\begin{align}
    \sup_n \tnorm{\psi_{n}}_{H^{1/2}} < \infty.
\end{align}
Since~\(K_a\) is a compact operator and~\(\{\psi_n\}\) is bounded, we can extract a subsequence~\(\{\psi_{n_k}\}\) such that~$K_a(\psi_{n_k})\to w\in H^\frac{1}{2}$. Recall that
$\psi_{n_k}=(P^+-P^-)^{-1}(\nabla J_a(\psi_{n_k})+K_a(\psi_{n_k}))$. Hence
\begin{align}
    \psi_{n_k} \to (P^+-P^-)^{-1}w \quad \text{in } H^{\frac{1}{2}}.
\end{align}
\end{proof}

We still hope to obtain an existence result for all~$\beta>3$.
To this aim we strengthen the Palais--Smale condition a little by imposing an asymptotic Pohozaev condition. 
This is weaker than the Cerami condition, but it appears more naturally in the deformation theory and it suffices for our purpose. 

\begin{lemma}\label{PPS condition for beta>3}
    Assume~\(\beta > 3\). Let~\(\{\psi_n\}\) be an~\(L^2\)-bounded Palais-Smale sequence for~\(J_a\) at level~\(c\), satisfying~$dJ_a(\psi_n)[\psi_n]\to 0$. Then~\(\{\psi_n\}\) possesses a strongly convergent subsequence in~\(H^{\frac{1}{2}}\).
\end{lemma}

\begin{proof}
    The proof of this lemma differs fundamentally from that of Lemma~\ref{PS condition for beta>7/2} in~\eqref{intF estimate}. Since here we have~$dJ_a(\psi_n)[\psi_n]\to 0$, we can obtain
    \begin{align}
        \int_{\mathbb{T}^3}F(x,\psi_n)\dd x \le\frac{2J_a(\psi_n)}{\alpha_1-2} -\frac{dJ_a(\psi_n)[\psi_n]}{\alpha_1-2}\le \frac{2\sup_n J_a(\psi_n)}{\alpha_1-2} +\frac{\sup_n{(-dJ_a(\psi_n)[\psi_n])}}{\alpha_1-2}.
    \end{align}
From this, we can rewrite equation \eqref{eq:bounded estimate} as\begin{align}
    \tnorm{\psi_n}_{H^{1/2}}^2\le C(1+\tnorm{\psi_n}_{H^{1/2}}+\tnorm{\psi_n}_{H^{1/2}}^{6/\beta}),
\end{align}
where~$C=C(\alpha_1,A_5,m,\beta,\sup_n\|\psi_n\|_2,\sup_n|J_a(\psi_n)|)$ is independent of~$n$. 
Consequently,~\(\psi_n\) is bounded in~\(H^\frac{1}{2}\). Similar to the lemma~\ref{PS condition for beta>7/2}, we can prove that the sequence~\(\psi_n\) has a strongly convergent subsequence in~$H^\frac{1}{2}$. 
\end{proof}

Since the functional~$J$ is a~$C^1$ functional, the limit of the convergent subsequence above is necessarily a critical point of~$J$, namely, a weak solution of~\eqref{eq:NDE-spatial}.
Moreover, by elliptic regularity theory, the weak solutions of~\eqref{eq:NDE-spatial} in~$H^{\frac{1}{2}}(\T^3,\C^4)$ are~$C^{1,\alpha}$; see~\cite{WZ2026Stationary}.

\section{Deformations and min-max levels}\label{sect:minimax}

From now on the strategy starts to be different from that in~\cite{WZ2026Stationary}.
In~\cite{WZ2026Stationary} the deformation class is designed for a fixed~$a$ and fixed~$\eps>0$. 
Here we will choose a deformation class which works for a large range of frequency~$a$, in order to obtain min-max levels which are monotone in~$a$. 

We will fix a compact interval~$I=[a_-,a_+]\Subset(0,m)
$ and let~$\mathscr{C}(R)$ and $ \mathscr{S}^+(r)$ be the linking cylinder and the
positive sphere chosen above, uniformly for~$a\in I$.
The deformation class below may depend on~$I$ through
~$\mathscr{C}(R)$, but it is independent of the particular frequency~$a\in I$.

As discussed in the previous section, we need an additional Pohozaev-type condition on the Palais--Smale sequence to gain compactness.
We note that Jeanjean \cite{Jeanjean1997} used an auxiliary functional on the product of the \(L^2\)-sphere with \(\mathbb R\) to bring in the Pohozaev-type condition, and Ikoma and Tanaka \cite{IkomaNorihisa} built the deformation on the product of \(\mathbb R\) with the constraint manifold and then projected it back to the constraint manifold. 
Both works used the  spatial dilation~$x\to e^\theta x$ on the space variables to produce a Pohozaev--Palais--Smale sequence for the corresponding functional.
However, this dilation cannot be carried out unless the domain has a cone structure, and we cannot directly use it to study periodic solutions with a fixed period. 
The idea, nevertheless, still helps in the following way. 

Similar to~\cite{Jeanjean1997}, we consider the augmented space
\begin{align}
    X=\mathbb R\times H^\frac{1}{2}(\mathbb T^3,\mathbb C^4),
\end{align}
equipped with the norm
\begin{align}
    \|z\|_X=\|(\theta,\psi)\|_X=\sqrt{\theta^2+\tnorm{\psi}_{H^{1/2}}^2}, \qquad 
 \forall z=(\theta,\psi)\in X.
\end{align}
Instead of rescaling the spatial variable~\(x\), we let the extra variable~\(\theta\) act only on the spinor value, giving rise to the map
\begin{align}
    p(\theta,\psi)=e^{\theta}\psi.
\end{align}
Define an augmented functional on~\(X\) by
\begin{align}
    \widetilde J_a(\theta,\psi)=J_a(p(\theta,\psi))=J_a(e^{\theta}\psi).
\end{align}
Denote the embedding of~$H^\frac{1}{2}(\T^3,\C^4)$ into \(X\) by
\begin{align}
    i:H^\frac{1}{2}\to X,\qquad i(\psi)=(0,\psi),
\end{align}
so that~$p\circ i=\operatorname{Id}_{H^{1/2}}$. 
Then
\begin{align}
    \widetilde{J}\circ i(\psi)=\widetilde J_a(0,\psi)=J_a(\psi)\qquad\text{for every }\psi\in H^{1/2}.
\end{align}
This shows that the construction is compatible with the original variational problem.
Moreover, the gradient of~\(\widetilde J_a\) on~\(X\) is 
\begin{align}
    \nabla^X \tilde{J}_a(\theta, \psi) = (dJ_a(e^{\theta}\psi)[e^{\theta}\psi], e^\theta \nabla^{H^{1/2}} J_a(e^{\theta}\psi))
\end{align}
with squared norm
\begin{align}
\|\nabla^X \tilde{J}_a(\theta, \psi)\|_X^2
=&  |dJ_a(e^{\theta}\psi)[e^{\theta}\psi]|^2 + e^{2\theta}\tnorm{\nabla^{H^{1/2}} J_a(e^{\theta}\psi)}_{H^{{1/2}}}^2 \\
=&|dJ_a(e^{\theta}\psi)[e^{\theta}\psi]|^2 + e^{2\theta}\tnorm{dJ_a(e^{\theta}\psi)}_{H^{-{1/2}}}^2.
\end{align}
Recalling that~$\nabla^{H^{1/2}} J_a(\psi) = (P^+ - P^-)\psi - K_a(\psi)$, we can split the gradient into a main part and a remaining part:
\begin{align}
    \nabla^X \tilde{J}_a(\theta, \psi) 
= (0, e^{2\theta} (P^+-P^-) \psi) - \mathcal{K}_a(\theta, \psi),
\quad \text{ with }
\mathcal{K}_a(\theta, \psi) = (-dJ_a(e^{\theta}\psi)[e^{\theta}\psi], e^\theta K_a(e^{\theta}\psi)).
\end{align}
The continuous mapping~$\mathcal{K}_a$ is compact: the first component is a real-valued function that is bounded on bounded sets; the second component is compact since~\(K_a\) is. By Lemma ~\ref{lemma:approximation2}, we may choose a locally Lipschitz compact approximation~\(\tilde{\mathcal K}_a\) of~\(\mathcal K_a\). 

We now define the admissible vector fields. A vector field~\(W\) on ~\(X\) is said to be~\emph{admissible} if it has the form
    \begin{align}
        W(\theta,\psi)
	=
	\eta(\theta,\psi)
	\bigl((0,e^{2\theta}(P^+-P^-)\psi)-\tilde{\mathcal K}(\theta,\psi)\bigr),
    \end{align}
where 
	\begin{enumerate}
		\item[(W1)]
		$\eta:X\to[0,1]$ is locally Lipschitz,
		
		\item[(W2)]
		$\tilde{\mathcal K}:X\to X$ is locally Lipschitz and compact,
		
		\item[(W3)]
		$W(0,\psi)=0$ for every~$\psi\in\partial\mathscr C(R)$,
		
		\item[(W4)]
		$\|W(z)\|_X\le1$ for every~$z\in X$.
	\end{enumerate}
As a bounded and locally Lipschitz vector field,~$-W$ generates a global flow~$\phi_t^W:X\to X$ such that
\begin{align}
    \begin{cases}
        \frac{\p\phi^W_t(z)}{\p t} = - W(\phi^W_t(z)), & \quad \forall z \in X, \; \forall t\geq 0, \\
        \phi^W_0(z)=z, & \quad \forall z\in X.
    \end{cases}
\end{align}
The vector fields are defined on the augmented space~\(X\), while the associated deformations act on the original space~\(H^{1/2}\) through
\begin{align}
   \Phi_t^W=p\circ \phi_t^W\circ i. 
\end{align}
These maps~$\Phi^W_t$ are continuous but need not satisfy the semigroup property on~\(H^{1/2}\).

We define the deformation class~\(\Gamma_I\) by taking finite compositions of such maps:
\begin{align}
    \Gamma_I\coloneqq \braces{ \Phi^{W_k}_{t_k}\circ \cdots\circ \Phi^{W_1}_{t_1} \mid W_j \mbox{ is an admissible vector field}, t_j\geq 0, \; 0\leq j\leq k, \;  k\in\mathbb{N} }, 
\end{align}
where the empty composition (i.e.~$k=0$) is understood as the identity map, so that~\(\operatorname{Id}_{H^{1/2}}\in\Gamma_I\).

At this point, we do not know whether the elements in $\Gamma_I$ are also flows on~$H^\frac{1}{2}$, and we need to show that the elements in~$\Gamma_I$ maintain the  local linking structure.

\begin{lemma}
\label{lem:deformation-structure}
Every~$\gamma\in\Gamma_I$ is continuous on~\(H^\frac{1}{2}(\T^3,\C^4)\), restricts to the identity on~$\partial\mathscr C(R)$, and maps bounded sets into
bounded sets. Moreover, there exist continuous maps
\begin{align}
    u_\gamma:H^\frac{1}{2}\to\mathbb R,
    \qquad
    C_\gamma:H^\frac{1}{2}\to H^{\frac{1}{2},-},
\end{align}
such that
\begin{align}
    P^-\gamma(\psi)
    =
    e^{u_\gamma(\psi)}P^-\psi+ C_\gamma(\psi),
    \qquad \psi\in H^\frac{1}{2}.
\end{align}
The function~$u_\gamma$ is bounded, and
~$C_\gamma$ is compact.

If
\begin{align}
    \gamma
    =
    \Phi_{t_k}^{W_k}\circ\cdots\circ\Phi_{t_1}^{W_1},
    \qquad
    T_\gamma=\sum_{j=1}^k t_j,
\end{align}
then
\begin{align}
    \tnorm{\gamma(\psi)}_{H^\frac{1}{2}}
    \le e^{T_\gamma}\bigl(\tnorm{\psi}_{H^\frac{1}{2}}+T_\gamma\bigr)
    \qquad\text{for every }\psi\in H^\frac{1}{2}.
\end{align}
\end{lemma}

\begin{proof}
    We first consider a single deformation~$\Phi_t^W=p\circ \phi_t^W\circ i$ where~$\phi_t^W(z)=(\theta_t(z),\psi_t(z))$ is the flow generated by~$-W$, with 
\begin{align}
     W(\theta,\psi)=
	\eta(\theta,\psi)
	\bigl((0,e^{2\theta}(P^+-P^-)\psi)-\tilde{\mathcal K}(\theta,\psi)\bigr),\quad\tilde{\mathcal{K}}=(\tilde{\mathcal{K}}_\mathbb{R},\tilde{\mathcal{K}}_{H^{1/2}}).
\end{align}
For~$\psi\in \partial\mathscr C(R)$, by condition (W3), we have ~$W(0,\psi)=0$, which means
\begin{align}
    \phi_t^W(0,\psi)=(0,\psi),\qquad\psi=\Phi_t^W(\psi).
\end{align}
Fix~$\psi_0\in  H^\frac{1}{2}$ and set~$z_0=(0,\psi_0)$. By condition (W4), we have
\begin{align}
    \|\phi_t^W(z_0)-\phi_0^W(z_0)\|_X\le \int_0^t\|W(\phi_s^W(z_0))\|_Xds\le t,
\end{align}
which implies~$|\theta_t(z_0)|\le t,~\tnorm{\psi_t(z_0)-\psi_0(z_0)}_{H^{1/2}}\le t$. Hence we have 
\begin{align}
\tnorm{\Phi_t^W(\psi_0)}_{H^{1/2}}=\tnorm{p(\phi_t^W(z_0))}_{H^{1/2}}=\tnorm{e^{\theta_t(z_0)}\psi_t(z_0)}_{H^{1/2}}\le e^t(t+\tnorm{\psi_0}_{H^{1/2}}).
\end{align}
Consequently,~\(\Phi_t^W\) is bounded on bounded sets. Let ~$(\psi_t(z_0))^-=P^-\psi_t(z_0)$. Then we have 
\begin{align}
    \frac{d}{dt}(\psi_t(z_0))^-&=P^-\frac{d}{dt}(\psi_t(z_0))=P^-(\eta(\phi_t^W(z_0))(\tilde{\mathcal K}_{H^{1/2}}(\phi_t^W(z_0))-e^{2\theta_t(z_0)}(P^+-P^-)\psi_t(z_0)))\\
    &=\eta(\phi_t^W(z_0))(P^-\tilde{\mathcal K}_{H^{1/2}}(\phi_t^W(z_0))+e^{2\theta_t(z_0)}P^-\psi_t(z_0))\\
    &=\eta(\phi_t^W(z_0))e^{2\theta_t(z_0)}(\psi_t(z_0))^-+\eta(\phi_t^W(z_0))P^-\tilde{\mathcal K}_{H^{1/2}}(\phi_t^W(z_0)).
\end{align}
Here note that~$\eta$ is a function on the space~$X$ and commutes with the projection~$P^-$.  
Solving this ordinary differential equation by variation of constants, we obtain
\begin{align}
    (\psi_t(z_0))^-=e^{u^W_{t}(z_0)}(\psi_0(z_0))^-+\int_0^te^{u^W_{t}(z_0)-u^W_{s}(z_0)}\eta(\phi_s^W(z_0))P^-\tilde{\mathcal K}_{H^{1/2}}(\phi_s^W(z_0))ds,
\end{align}
where~$u_{t}^W(z_0)=\int_0^t\eta(\phi_s^W(z_0))e^{2\theta_s(z_0)}ds$. Since~$P^-\Phi_t^W(\psi_0)=P^-(e^{\theta_t(z_0)}\psi_t(z_0))=e^{\theta_t(z_0)}(\psi_t(z_0))^-$, we have
\begin{align}\label{eq:negative of Phi-W-t}
P^-\Phi_t^W(\psi_0)=e^{\theta_t(z_0)+u^W_{t}(z_0)}(\psi_0(z_0))^-+e^{\theta_t(z_0)}\int_0^te^{u^W_{t}(z_0)-u^W_{s}(z_0)}\eta(\phi_s^W(z_0))P^-\tilde{\mathcal K}_{H^{1/2}}(\phi_s^W(z_0))\dd s,
\end{align}
and~$|\theta_t(z_0)+u^W_{t}(z_0)|\le t+\frac{e^{2t}-1}{2}$.

We claim that the second summand in~\eqref{eq:negative of Phi-W-t} is compact. 
Indeed, by condition (W2),~$\tilde{\mathcal{K}}_{H^{1/2}}$ is compact. 
For a bounded set~$B\subset H^\frac{1}{2}$ and~$P^-$ continuous, the set
\begin{align}
    \tilde{B}=\overline{P^-\tilde{\mathcal K}_{H^{1/2}}\{\phi_s^W(0,\psi):\psi\in B,~0\le s\le t \}}^{H^\frac{1}{2}}
\end{align}
is compact. 
For fixed~$t>0$ and~$\psi\in B$, we have 
\begin{align}
    e^{\theta_t(z)}e^{u^W_{t}(z)-u^W_{s}(z)}\eta(\phi_s^W(z))\le e^{t+\frac{e^{2t}-1}{2}}<\infty.
\end{align}
Then we define 
\begin{align}
    \tilde{B}_t=\{\lambda v:0\le \lambda\le  e^{t+\frac{e^{2t}-1}{2}},~v\in\tilde{B} \}.
\end{align}
Fix~$\eps>0$ and take a finite~$\eps$-net~$\{v_1,v_2,\cdots,v_N\}\subset \tilde{B}_t$. Then, for any~$s\in [0,t]$, we have 
\begin{align}
    \tnorm{e^{\theta_t(z)}e^{u^W_{t}(z)-u^W_{s}(z)}\eta(\phi_s^W(z))P^-\tilde{\mathcal K}_{H^{1/2}}(\phi_s^W(z))-v_j}_{H^\frac{1}{2}}<\eps.
\end{align}
Then we can divide~$[0,t]$ into measurable sets~$E_1,\cdots,E_N$, hence
\begin{align}
    \tnorm{\frac{1}{t}\int_0^te^{\theta_t(z)}e^{u^W_{t}(z)-u^W_{s}(z)}\eta(\phi_s^W(z))P^-\tilde{\mathcal K}_{H^{1/2}}(\phi_s^W(z))-
    \frac{1}{t}\int_0^t\sum_{j=1}^Nv_j\indfun_{E_j}(s)}_{H^\frac{1}{2}}
    \le 
    \eps.
\end{align}
On the other hand, the sum
\begin{align}
    \frac{1}{t}\int_0^t\sum_{j=1}^Nv_j\indfun_{E_j}(s)=\sum_{j=1}^N\frac{|E_j|}{t}v_j%\in \operatorname{ConvexHull}(\tilde{B}_t)=\{\sum_{i=1}^m\lambda_iu_i:m\ge 1,u_i\in \tilde{B}_t,\lambda_i\ge 0,\sum_{i=1}^m\lambda_i=1\}.
\end{align}
lies in the closed convex hull of~$\tilde{B}_t$, and so does
%Hence we have 
\begin{align}
    \frac{1}{t}\int_0^te^{\theta_t(z)}e^{u^W_{t}(z)-u^W_{s}(z)}\eta(\phi_s^W(z))P^-\tilde{\mathcal K}_{H^{1/2}}(\phi_s^W(z)). % \in \overline{\operatorname{ConvexHull}(\tilde{B}_t)}^{H^\frac{1}{2}}.
\end{align}
In a Hilbert space, the closed convex hull of a compact set is compact \cite[Proposition 1.41]{vanNeerven2022FunctionalAnalysis}.
Hence the~$H^{1/2}$-closure of the convex hull of~$\tilde{B}_t$ is a compact set. 
It follows that the second term on the right-hand side of~\eqref{eq:negative of Phi-W-t} is compact.

Next we consider~$\gamma=\Phi_{t_2}^{W_2}\circ\Phi_{t_1}^{W_1}$. 
For~$z=(0,\psi)$, we have 
\begin{align}
    P^-(\Phi_{t_1}^{W_1}(\psi))=e^{\theta_{t_1}(z)+u_{t_1}^{W_1}(z)}P^-\psi+C_{t_1}^{W_1}(\psi).
\end{align}
Let~$z_1=(0,\Phi_{t_1}^{W_1}(\psi))$, we obtain
\begin{align}
    P^-((\Phi_{t_2}^{W_2}\circ\Phi_{t_1}^{W_1})(\psi))&=e^{\theta_{t_2}(z_1)+u_{t_2}^{W_2}(z_1)}P^-(\Phi_{t_1}^{W_1}(\psi))+C_{t_2}^{W_2}(\Phi_{t_1}^{W_1}(\psi))\\
    &=e^{\theta_{t_2}(z_1)+u_{t_2}^{W_2}(z_1)}(e^{\theta_{t_1}(z)+u_{t_1}^{W_1}(z)}P^-\psi+C_{t_1}^{W_1}(\psi))+C_{t_2}^{W_2}(\Phi_{t_1}^{W_1}(\psi)).
\end{align}
Then 
\begin{align}
    P^-(\Phi_{t_2}^{W_2}\circ\Phi_{t_1}^{W_1})(\psi)=e^{u_\gamma(\psi)}P^-\psi+C_\gamma(\psi),
\end{align}
with 
\begin{align}
    u_\gamma(\psi)=u^{W_1}_{t_1}(0,\psi)+u^{W_2}_{t_2}(0,\Phi_{t_1}^{W_1}(\psi))+\theta_{t_2}(0,\Phi_{t_1}^{W_1}(\psi))+\theta_{t_1}(0,\psi),
\end{align}

\begin{align}
    C_\gamma(\psi)=e^{\theta_{t_2}(0,\Phi_{t_1}^{W_1}(\psi))+u^{W_2}_{t_2}(0,\Phi_{t_1}^{W_1}(\psi))}C_{t_1}^{W_1}(\psi)+C_{t_2}^{W_2}(\Phi_{t_1}^{W_1}(\psi))
\end{align}
We see via a similar argument that~$u_\gamma$ is bounded, and~$C_\gamma$ is compact, provided~$t$ is bounded.
Moreover, denoting~$ T_\gamma=t_1+t_2$, we have 
\begin{align}
 \tnorm{\gamma(\psi)}_{H^{1/2}}\le e^{t_2}(t_2+\tnorm{\Phi_{t_1}^{W_1}(\psi)}_{H^{1/2}}) \le e^{T_\gamma}(T_\gamma+\tnorm{\psi}_{H^{1/2}}).   
\end{align}
The case of a general~$\gamma=\Phi_{t_k}^{W_k}\circ\cdots\circ\Phi_{t_1}^{W_1}$ follows by induction. 
\end{proof}

\begin{lemma}
\label{lem:spectral-intersection}
For every~$\gamma\in\Gamma_I$,
\begin{align}
        \gamma(\mathscr C(R))\cap \mathscr{S}^+(r)\ne\varnothing.
\end{align}
\end{lemma}

\begin{proof}
    For each~$n\geq 1$, consider the finite-dimensional cylinder
\begin{align}
    \mathscr C_{n}(R) \coloneqq
    \mathscr C(R)\cap(H_n^{\frac{1}{2},-}\oplus\mathbb R e).
\end{align}
Its relative interior in~$H^{\frac{1}{2},-}_n \times \R$ is 
\begin{align}
    \Omega_n
    :=
    \left\{
        (\psi^-,\lambda)\in H_n^{\frac{1}{2},-}\times\mathbb R:
       \tnorm{\psi^-}_{H^{1/2}}<R,\quad 0<\lambda<R
    \right\}.
\end{align}
Consider the map
\begin{align}
     f_n:\mathscr C_{n}(R)\longrightarrow
    H_n^{\frac{1}{2},-}\times\mathbb R,\qquad  f_n(\psi^-,\lambda)
    =
    \left(
        P_n^-\gamma(\psi^-+\lambda e),
      \tnorm{P^+\gamma(\psi^-+\lambda e)}_{H^{1/2}}
    \right).
\end{align}
If~$(\psi^-,\lambda)\in\partial\mathscr C_{n}$, we have~$  f_n(\psi^-,\lambda)=\left(
        P_n^-(\psi^-+\lambda e),
      \tnorm{P^+(\psi^-+\lambda e)}_{H^{1/2}}
    \right)=(\psi^-,\lambda)$.
    
For~$0<r<R$, we have~$\deg(f_n,\Omega_n,(0,r))= \deg(\operatorname{Id},\Omega_n,(0,r))=1$. 
Hence there exists
    \begin{align}
            \psi_n=\psi^-_n+\lambda_ne\in\mathscr C_{n}(R)
    \end{align}
such that 
\begin{align}
    P_n^-\gamma(\psi_n)=0,~
  \tnorm{P^+\gamma(\psi_n)}_{H^{1/2}}=r.
\end{align}
By lemma~\ref{lem:deformation-structure}, we have~$ P^-\gamma(\psi_n)
    =
    e^{u_\gamma(\psi_n)}P^-\psi_n+C_\gamma(\psi_n)$.
Applying~\(P_n^-\) to both sides, we obtain 
\begin{align}
    P_n^-P^-\gamma(\psi_n)=0=e^{u_\gamma(\psi_n)} P_n^-\psi_n +P_n^-C_\gamma(\psi_n).
\end{align}
Since~\(\psi_n\) is bounded, so are~\(u_\gamma(\psi_n)\) and~$\lambda_n$, and since~\(C_\gamma\) is compact, we can obtain a subsequence~$n_k$ such that 
\begin{align}
    u_\gamma(\psi_{n_k})\xrightarrow{k\to \infty}u_*,~C_\gamma(\psi_{n_k})\xrightarrow{k\to \infty}C_*,~\lambda_{n_k}\xrightarrow{k\to\infty}\lambda_*.
\end{align}
By~$\psi_{n_k}^-=-e^{-u_\gamma(\psi_{n_k})}P_{n_k}^-C_\gamma(\psi_{n_k})$, we have~$\psi_{n_k}^-\xrightarrow{k\to \infty}\psi_*^-$. It follows that~$\psi_{n_k}\xrightarrow{k\to \infty}\psi_*$.
Therefore,~$\psi_*\in  \mathscr C(R)$ and~$\tnorm{P^+\gamma(\psi_*)}_{H^{1/2}}=r$.

On the other hand, for~$n_k>n$, we have
\begin{align}
    P_n^-\gamma(\psi_{n_k})=P_n^-P_{n_k}^-\gamma(\psi_{n_k})=0,
\end{align}
which means that
~$P_n^-\gamma(\psi_*)=0$.
It follows that~$P^-\gamma(\psi_*)=0$. 
That is,~$\gamma(\psi_*)\in  \mathscr{S}^+(r)$.
\end{proof}

Since~\(\Gamma_I\) contains the identity map and every~\(\gamma\in\Gamma_I\)
maps bounded sets into bounded sets, the supremum in the definition below
is finite.
For~$a\in I$, define
\begin{align}
    \Lambda_I(a)
    \coloneqq
    \inf_{\gamma\in\Gamma_I}
    \sup_{\psi\in\mathscr C(R)}J_a(\gamma(\psi)).
\end{align}
Recall that the class~$\Gamma_I$ and the cylinder~$\mathscr C(R)$ are fixed throughout the interval~$I=[a_-,a_+]\subset(0,m)$. 
Next we consider the monotonicity of~$\Lambda_I(a)$ with respect to~$a\in I$. 
The monotonicity of the min-max levels will imply almost everywhere differentiability in~$a$, and in turn the existence of an~$L^2$-bounded Palais--Smale sequence.
This is the well-known monotonicity trick due to Struwe and Jeanjean, see~\cite{Jeanjean1997,Struwe1988existence,Struwe2008variational} and also~\cite{Ding1999}. 

\begin{lemma}\label{lemma:minimax-properties}
The minimax value~$\Lambda_I$ has the following properties.
\begin{enumerate}
    \item[(i)]
    For every~$a\in I$,
\begin{align}
    0<c_*\le \Lambda_I(a)
        \le\frac{m-a}{2m}R^2.
\end{align}
    \item[(ii)]
    The function~$\Lambda_I$ is nonincreasing in~$a\in I$.

    \item[(iii)]
    The function~$\Lambda_I$ is upper semicontinuous on~$I$. 

    % \item[(iv)]
    % The function $\Lambda_I$ has at most countably many
    % discontinuities. At every interior discontinuity
    % $a_0$, one has
    % \[
    %     \Lambda_I(a_0+)<\Lambda_I(a_0)=\Lambda_I(a_0-).
    % \]
    % Moreover, $\Lambda_I$ is differentiable almost everywhere
    % in $(a_-,a_+)$, and its derivative is nonpositive
    % wherever it exists.
\end{enumerate}

\end{lemma}

\begin{rmk}
    Since~$\Lambda_I$ is nonincreasing and upper-semicontinuous, we see that it is also left-continuous.
    It is unclear to us whether~$\Lambda_I$ is continuous in~$a$ or not. 
\end{rmk}

\begin{proof}[Proof of Lemma~\ref{lemma:minimax-properties}]
    (i) Taking~$\gamma=\Id\in \Gamma_I$ and applying Lemma~\ref{lemma:level separation}, we have
    \begin{align}
        \Lambda_I(a)\le \sup_{\psi\in\mathscr C(R)}J_a(\psi)\le \frac{m-a}{2m}R^2. 
    \end{align}
    By Lemma~\ref{lem:spectral-intersection}, choose~$\psi_0\in \gamma(\mathscr C(R))\cap \mathscr{S}^+(r)$, using Lemma~\ref{lemma:level separation} again. Hence 
    \begin{align}
        \sup_{\psi\in\mathscr C(R)}J_a(\gamma(\psi))\ge J_a(\psi_0)\ge c_*>0.
    \end{align}
    Since~\(\gamma\in\Gamma_I\) is arbitrary, we obtain
    \begin{align}
        0<c_*\le \Lambda_I(a)
        \le\frac{m-a}{2m}R^2.
    \end{align}
    (ii) Note that for~$a_-\leq b\leq a \leq a^+ $, 
    \begin{align}
            J_a(\psi)=J_b(\psi)+\frac{b-a}{2}\|\psi\|_2^2 \leq J_b(\psi). 
    \end{align}
    For each~$\gamma\in\Gamma_I$, we have
    \begin{align}
        \sup_{\psi\in\mathscr C(R)}J_a(\gamma(\psi))
    \le
    \sup_{\psi\in\mathscr C(R)}J_b(\gamma(\psi)).
    \end{align}
    Hence~$\Lambda_I(a)\le \Lambda_I(b)$.
    
(iii) By Lemma~\ref{lem:deformation-structure},
~$\gamma(\mathscr C(R))$ is bounded in~$H^\frac{1}{2}(\mathbb{T}^3,\mathbb{C}^4)$, so we have~$\sup_{\psi\in \gamma(\mathscr C(R))}\|\psi\|_2<\infty$. Hence 
\begin{align}
    J_a(\psi)\le J_b(\psi)+\frac{|a-b|}{2}\sup_{\psi\in \gamma(\mathscr C(R))}\|\psi\|_2^2,\quad J_b(\psi)\le J_a(\psi)+\frac{|a-b|}{2}\sup_{\psi\in \gamma(\mathscr C(R))}\|\psi\|_2^2.
\end{align}
Taking the supremum, we obtain
\begin{align}
    \left|\sup_{\psi\in \gamma(\mathscr C(R))}J_a(\psi)-\sup_{\psi\in \gamma(\mathscr C(R))}J_b(\psi)\right|
\le \frac{|a-b|}{2}\sup_{\psi\in \gamma(\mathscr C(R))}\|\psi\|_2^2.
\end{align}
Fix~$a_0\in I$ and~$\delta>0$.
Choose~$\gamma_\delta\in\Gamma_I$ such that ~$\sup_{\gamma_\delta(\mathscr C(R))}J_{a_0}
    \le \Lambda_I(a_0)+\delta$.
For~$a\in I$, we have
\begin{align}
\Lambda_I(a)\le \sup_{\gamma_\delta(\mathscr C(R))}J_{a}\le \sup_{\gamma_\delta(\mathscr C(R))}J_{a_0}+\frac{|a-a_0|}{2}\sup_{\psi\in \gamma_\delta(\mathscr C(R))}\|\psi\|_2^2
\le \Lambda_I(a_0)+\delta+\frac{|a-a_0|}{2}\sup_{\psi\in \gamma_\delta(\mathscr C(R))}\|\psi\|_2^2. 
\end{align}
It follows that~$\Lambda_I$ is upper semicontinuous. 
\end{proof}

We will show that~\(\Lambda_I(a)\) is a critical value for almost every~\(a\in I\) in the next section. 
The main tool is the following deformation lemma.

\begin{lemma}\label{lem:deformation}
Fix~\(a\in I\) and~\(\mu,\rho,\tau>0\). There exists
~$\varepsilon_0=\varepsilon_0(\mu,\rho,\tau)\in(0,\mu/2)$
with the following property. Let~\(0<\varepsilon\le\varepsilon_0\) and
let~\(U\subset H^\frac{1}{2}\) be a nonempty bounded set satisfying
\begin{align}
     \sup_UJ_a\le\mu+\varepsilon.
\end{align}
Suppose that~\(\{\psi\in U| J_a(\psi)\ge\mu-\varepsilon\}\ne\varnothing\) and that on the set
\begin{align}
    \mathcal U
    \coloneqq 
\{z\in X||\tilde{J}_a(z) - \mu| \le 2\varepsilon, \; \mathrm{dist}_X(z,\{0\}\times\{\psi\in U| J_a(\psi)\ge\mu-\varepsilon\}) \le 2\rho\},
\end{align}
we have
\begin{equation}\label{eq:local-gradient-gap}
 \|\nabla^X \tilde{J}_a(z)\|_X \ge \tau.
\end{equation}
Then there exists~\(\gamma\in\Gamma_I\) such that
\begin{align}
 J_a(\gamma(\psi))\le J_a(\psi)\quad \forall \psi\in H^\frac{1}{2}, & & \mbox{ and } \qquad
 \sup_{\gamma(U)}J_a\le\mu-\varepsilon.
\end{align}
If~\(\{\psi\in U| J_a(\psi)\ge\mu-\varepsilon\}=\varnothing\), the identity map meets the requirement.
\end{lemma}

\begin{proof}
    By Lemma~\ref{lemma:approximation2}, choose a locally Lipschitz compact
map~\(\mathcal K_{a,\tau}:X\to X\) such that
\begin{align}
     \sup_{z\in X}\|{\mathcal K_{a,\tau}(z)-\mathcal K_a(z)}\|_X\le\frac{\tau}{4}.
\end{align}
Set~\(V(z)=\nabla^X \tilde{J}_a(z)+\mathcal K_a(z)-\mathcal K_{a,\tau}(z)\), ~$z\in X$. We have 
\begin{align}
    \sup_{z\in X}\|V(z)-\nabla^X \tilde{J}_a(z)\|_X\le \frac{\tau}{4}.
\end{align}
In the region~$\mathcal U$ we have
\begin{align}
     (\nabla^X \tilde{J}_a(z),V(z))_X
     &=(\nabla^X\tilde{J}_a(z),V(z)-\nabla^X\tilde{J}_a(z)+\nabla^X\tilde{J}_a(z))_X\\
     &\ge\|\nabla^X \tilde{J}_a(z)\|_X^2-\|\nabla^X \tilde{J}_a(z)\|_X\|V(z)-\nabla^X \tilde{J}_a(z)\|_X\\
     &\ge\tfrac34\|\nabla^X \tilde{J}_a(z)\|_X^2,
\end{align}
and
\begin{align}
     \|V(z)\|_X\le \|V(z)-\nabla^X \tilde{J}_a(z)\|_X+\|\nabla^X \tilde{J}_a(z)\|_X\le \frac{5}{4}\|\nabla^X \tilde{J}_a(z)\|_X,
\end{align}
so that 
\begin{align}
     (\nabla^X \tilde{J}_a(z),V(z))_X\ge\tfrac34\|\nabla^X \tilde{J}_a(z)\|_X^2\ge \frac{3}{5}\|V(z)\|_X\|\nabla^X \tilde{J}_a(z)\|_X\ge \frac{3\tau}{5}\|V(z)\|_X.
\end{align}
Next, we choose two cutoff functions:
\begin{align}
    \chi_E(t)=
\begin{cases}
  1,&|t-\mu|\le\varepsilon,\\
  (2\varepsilon-|t-\mu|)/\varepsilon,&\varepsilon<|t-\mu|<2\varepsilon,\\
  0,&|t-\mu|\ge2\varepsilon,
\end{cases}
\qquad
\chi_d(r)=
\begin{cases}
  1,&0\le r\le\rho,\\
  (2\rho-r)/\rho,&\rho<r<2\rho,\\
  0,&r\ge2\rho.
\end{cases}
\end{align}
In order to guarantee a positive lower bound for the X gradient on the region, we define
\begin{equation}
 \eta(z)=
 \frac{\chi_E(\tilde J_a(z))
       \chi_d(\dist_X(z,\{0\}\times \{\psi\in U| J_a(\psi)\ge\mu-\varepsilon\}))}
      {1+\|V(z)\|_X}.
\end{equation}
We then let~$W(z)=\eta(z)V(z)$. 
Since~\(\widetilde J_a\in C^1\) is locally Lipschitz, we have \(\eta\) is locally Lipschitz and~\(0\le\eta\le1\), so (W1) holds. 
Condition (W2) follows from the construction of~\(\mathcal K_{a,\tau}\). 
We choose~$\eps_0\le\frac{\mu}{4} $ so that~\(\mu-2\varepsilon\ge\mu/2>0\).
Then for~\(z=(0,\psi)\in(0,\partial\mathscr C(R))\), by Lemma~\ref{lemma:level separation} we have
\begin{align}
    |\tilde J_a(z)-\mu|=|J_a(\psi)-\mu|=-J_a(\psi)+\mu\ge \mu>2\eps
\end{align}
so that~$\chi_E(\widetilde J_a(z))=0$, and (W3) holds. 
By construction,~$\|W\|_X\le \frac{\|V\|_X}{1+\|V\|_X}\le 1$, which is (W4). 
Thus~$W$ is an admissible vector field.

Wherever~\(\eta(z)>0\), we have
\begin{align}
    d\tilde J_a(z)[W(z)]=(\nabla^X \tilde{J}_a(z),W(z))_X=\eta(z)(\nabla^X \tilde{J}_a(z),V(z))_X\ge\tfrac34\eta(z)\|\nabla^X \tilde{J}_a(z)\|_X^2\ge \frac{3\tau^2}{4}\eta(z)>0.
\end{align}
Hence~$d\tilde J_a(z)[-W(z)]<0$, namely the level of~$\tilde{J}_a$ is decreasing along~$\phi^{W}_t$. 

Recall that~\(\phi_t^W\) denotes the global flow generated by the vector field~\(-W\). Set
\begin{equation}
 T=\frac{2\varepsilon(4+5\tau)}{3\tau^2},\qquad
 \phi=p\circ \phi_{T}^W\circ i.
\end{equation}
Then~\(\phi\in\Gamma_I\) and~\(J_a\circ\phi\le J_a\).

Here we choose~$\varepsilon_0\le \frac{3\tau\rho}{20}$, hence set~$\varepsilon_0=\min\{\frac{\mu}{4},\frac{3\tau\rho}{20}\}$. Assume for contradiction that there exists~\(\psi_0\in U\) such that 
\begin{align}
    J_a(\phi(\psi_0))>\mu-\varepsilon.
\end{align}
We have 
\begin{align}
    \mu-\eps< J_a(\phi(\psi_0))=\tilde J_a(\phi_{T}^W(0,\psi_0))\le \tilde J_a(\phi_{t}^W(0,\psi_0))\le \tilde J_a(\phi_{0}^W(0,\psi_0))\le \mu+\eps.
\end{align}
Hence~$\chi_E(\tilde{J}_a(\phi_t^W(0,\psi_0))=1$.
At places where~\(\eta>0\), we have 
\begin{equation}\label{eq:energy-length}
 -\frac{d}{dt}\tilde J_a(\phi_t^W(0,\psi_0))
 =
 \eta(\phi_t^W(0,\psi_0))
 \bigl(\nabla^X \tilde{J}_a(\phi_t^W(0,\psi_0)),
 V(\phi_t^W(0,\psi_0))\bigr)_X
 \ge \frac{3\tau}{5}\|\dot \phi_t^W(0,\psi_0)\|_X.
\end{equation}

For each~$t\in [0,T]$, we have 
\begin{align}
    \dist_X(\phi_t^W&(0,\psi_0),~\{0\}\times \{\psi\in U| J_a(\psi)\ge\mu-\varepsilon\})\le \|\phi_t^W(0,\psi_0)-\phi_0^W(0,\psi_0)\|_X\\
    &\le \int_0^{t}\|\dot \phi_{s}^W(0,\psi_0)\|_X ds
    \le \frac{-5}{3\tau}\int_0^{t} \frac{d}{ds}\tilde J_a(\phi_s^W(0,\psi_0)) ds
    \le \frac{\rho}{2}.
\end{align}
Then~$ \chi_d(\dist_X(\phi_t^W(0,\psi_0),\{0\}\times \{\psi\in U| J_a(\psi)\ge\mu-\varepsilon\}))=1$.
Thus 
    \begin{align}
        \eta(\phi_t^W(0,\psi_0))=
 \frac{1}{1+\|V(\phi_t^W(0,\psi_0))\|_X}.
    \end{align}
    It follows that
\begin{align}
    -\frac{d}{dt}(\tilde J_a(\phi_t^W(0,\psi_0)))\
 \ge\frac{3\|\nabla^X \tilde{J}_a(\phi_t^W(0,\psi_0))\|_X^2}{4+5\|\nabla^X \tilde{J}_a(\phi_t^W(0,\psi_0))\|_X}
 \ge \frac{3\tau^2}{4+5\tau}.
\end{align}
Consequently,
\begin{align}
    \tilde J_a(\phi_{T}^W(0,\psi_0)) \le \tilde J_a(\phi_{0}^W(0,\psi_0))-\frac{3\tau^2}{4+5\tau} T
 \le\mu+\varepsilon-2\varepsilon=\mu-\varepsilon,
\end{align}
contradicting the assumption.
\end{proof}

\section{Existence of critical points for almost every frequency}
\label{sect:criticality}

We have seen that~$\Lambda_I(a)$ is monotonically non-increasing in~$a\in I=[a_-,a_+]$.
Hence it is almost everywhere differentiable in~$I$. 
\begin{lemma}\label{lemma:L2 bounded PPS}
    Suppose~$\Lambda_I$ is differentiable at~$a_0\in (a_-,a_+)$. 
    Then there exists a sequence~\(\{\psi_n\} \subset H^\frac{1}{2}(\T^3,\C^4)\) such that
\begin{align}
    J_{a_0}(\psi_n) \longrightarrow \Lambda_I(a_0),\quad \tnorm{dJ_{a_0}(\psi_n)}_{H^{-1/2}} \longrightarrow 0,
\quad dJ_{a_0}(\psi_n)[\psi_n] \longrightarrow 0,
\end{align}
and
\begin{align}
     \|\psi_n\|_2^2 \le 3(|\Lambda_I'(a_0)|+1).
\end{align}
\end{lemma}

\begin{proof}
By the differentiability of~$\Lambda_I$ at~$a_0$, we can choose $h_0$ such that for all~$0<h<h_0$ we have
\begin{align}
\Lambda'_I(a_0)-1\leq \frac{\Lambda_I(a_0 - h) - \Lambda_I(a_0)}{(a_0 -h) -a_0}\leq \Lambda'_I(a_0)+1.
\end{align}
% Then choose 
% \[
% h_* = \min \left\{ h_0, 1, \frac{a_0 - a_-}{2}, \frac{\Lambda_I(a_0)}{2(-\Lambda'_I(a_0)+2)}, \left[ \frac{3}{10(-\Lambda'_I(a_0)+2)} \right]^2 \right\} > 0,\quad h_*>h_n\downarrow 0.
% \]
Take~$h_n\searrow 0$ with~$h_n<h_0$. 
By the definition of~$\Lambda_I$, we can take~\(\gamma_n \in \Gamma_I\) such that
\begin{align}
\sup_{\psi\in \mathscr{C}(R)} J_{a_0-h_n}(\gamma_n(\psi)) \le \Lambda_I(a_0 - h_n) + h_n^2.
\end{align}
Let 
~$U_n := \gamma_n(\mathscr{C}(R))$. Each~\(U_n\) is bounded individually; they are not required to be uniformly bounded in~\(H^\frac{1}{2}\).

By the monotonicity of $J_a$, we have 
\begin{align}
\sup_{U_n} J_{a_0} \le \sup_{U_n} J_{a_0 - h_n} \le \Lambda_I(a_0) + (|\Lambda'_I(a_0)|+2) h_n.
\end{align}
Consider the nonempty set~$\{\psi\in U_n|J_{a_0}(\psi) \ge \Lambda_I(a_0) - h_n^2\}$.
In this set, we have 
\begin{align}\label{eq:L2 estimate-1}
    \frac{1}{2}\|\psi\|_2^2= \frac{J_{a_0 - h_n}(\psi)-J_{a_0}(\psi)}{h_n}\le 2h_n+\frac{\Lambda_I(a_0 - h_n) - \Lambda_I(a_0)}{h_n}\le 2h_n+|\Lambda'_I(a_0)|+1.
\end{align}
Now take 
\begin{align}
  \mu_n = \Lambda_I(a_0) + \frac{(|\Lambda'_I(a_0)|+2)h_n - h_n^2}{2}, \quad \rho_n = \tau_n = h_n^{1/4} 
\end{align}
and 
\begin{align}
    \varepsilon_n = \frac{(|\Lambda'_I(a_0)|+2)h_n + h_n^2}{2}. 
\end{align}
Then for~$h_n$ sufficiently small, we have 
\begin{align}
\sup_{U_n}J_{a_0}\le \mu_n+\varepsilon_n,\quad \varepsilon_n\le \min{\{\frac{\mu_n}{4},\frac{3\tau_n\rho_n}{20}\}},\quad\mu_n-2\eps_n\ge \frac{\mu_n}{2}.
\end{align}
We claim that in the set 
\begin{align}
\mathcal U_n:=\left\{ z \in X : |\tilde{J}_{a_0}(z) - \mu_n| \le 2\varepsilon_n, \quad \mathrm{dist}_X(z, \{0\} \times \{\psi\in U_n|J_{a_0}(\psi) \ge \Lambda_I(a_0) - h_n^2\}) \le 2\rho_n \right\},
\end{align}
there is a point~\(z_n\) such that~$\|\nabla^X \tilde{J}_{a_0}(z_n)\|_X<\tau_n$. 
We argue by contradiction and suppose that
\begin{align}
\|\nabla^X \tilde{J}_{a_0}(z)\|_X \ge \tau_n
\qquad \text{for all } z\in\mathcal U_n.
\end{align}
Applying Lemma~\ref{lem:deformation}, we can choose ~$\tilde{\gamma}_n\in\Gamma_I$ such that~$
\sup_{\tilde{\gamma}_n(U_n)}{J}_{a_0}\le \mu_n-\eps_n=\Lambda_I(a_0)-h_n^2$. Since~\(\Gamma_I\) is closed under compositions, we have~\(\tilde{\gamma}_n\circ\gamma_n\in\Gamma_I\). Then we have
\begin{align}
\Lambda_I(a_0)\le \sup_{\psi\in\mathscr{C}(R)}J_{a_0}(\tilde{\gamma}_n({\gamma}_n(\psi)))\le \sup_{\tilde{\gamma}_n(U_n)}{J}_{a_0}\le \Lambda_I(a_0)-h_n^2,
\end{align}
a contradiction!
Thus, for each~\(n\), we can find a point~\(z_n=(\theta_n,\tilde{\psi}_n)\in\mathcal U_n\) such that
\begin{align}
    \|\nabla^X \tilde{J}_{a_0}(z_n)\|_X<\tau_n.
\end{align}
Then we define~$\psi_n=p(z_n)=e^{\theta_n}\tilde{\psi}_n$, so  that 
\begin{align}
    \mu_n-2\eps_n\le J_{a_0}(\psi_n)\le \mu_n+2\eps_n,
\end{align}
which means
\begin{align}
\Lambda_I(a_0) - \frac{|\Lambda'_I(a_0)|+2}{2} h_n - \frac{3}{2} h_n^2 
 \le J_{a_0}(\psi_n) 
 \le \Lambda_I(a_0) + \frac{3(|\Lambda'_I(a_0)|+2)}{2} h_n + \frac{1}{2} h_n^2. 
 \end{align}
Thus~$J_{a_0}(\psi_n) \to \Lambda_I(a_0)$ as~$h_n\to 0$. 
For~\(z_n=(\theta_n,\tilde{\psi}_n)\in\mathcal U_n\), we necessarily have~$|\theta_n|\le 2\rho_n$. 
Hence
\begin{align}
    \tnorm{dJ_{a_0}(\psi_n)}_{H^{-1/2}}&\le e^{-\theta_n}\|\nabla^X \tilde{J}_{a_0}(z_n)\|_X \le e^{2\rho_n}\tau_n\xrightarrow{n\to \infty}0,\\
|dJ_{a_0}(\psi_n)[\psi_n]|&\le \|\nabla^X \tilde{J}_{a_0}(z_n)\|_X \le \tau_n\xrightarrow{n\to \infty}0.
\end{align}
To verify the boundedness in~\(L^2\), we choose~$\psi\in \{\psi\in U_n|J_{a_0}(\psi) \ge \Lambda_I(a_0) - h_n^2\}$, so that by~\eqref{eq:L2 estimate-1},
\begin{align}
    \|\tilde{\psi}_n\|_2&\le \|\tilde{\psi}_n-\psi\|_2+\|\psi\|_2
    \le \frac{1}{\sqrt{m}}\tnorm{\tilde{\psi}_n-\psi}_{H^{1/2}}+\sqrt{4h_n+2\frac{\Lambda_I(a_0 - h_n) - \Lambda_I(a_0)}{h_n}}.
\end{align}
Taking the infimum over~$\psi\in \{\psi\in U_n|J_{a_0}(\psi) \ge \Lambda_I(a_0) - h_n^2\} $, we arrive at 
\begin{align}
    \|\tilde{\psi}_n\|_2\le \frac{1}{\sqrt{m}}2\rho_n+\sqrt{4h_n+2\frac{\Lambda_I(a_0 - h_n) - \Lambda_I(a_0)}{h_n}}. 
\end{align}
Therefore
\begin{align}
    \|\psi_n\|_2=\|e^\theta\tilde{\psi}_n\|_2\le e^{2\rho_n}(\frac{1}{\sqrt{m}}2\rho_n+\sqrt{4h_n+2\frac{\Lambda_I(a_0 - h_n) - \Lambda_I(a_0)}{h_n}}).
\end{align}
The conclusion follows. 
\end{proof}

\begin{thm}\label{thm:existenct on I}
    Let~$I=[a_-,a_+]\subset(0,m)$. 
    Then for almost every~$a\in I$, the level~$\Lambda_I(a)$ is a critical level for~$J_a$. 
\end{thm}
\begin{proof}
    Almost every~$a\in I$ is a differentiable point for the monotone function~$\Lambda_I$ and at such a point, we can get a Pohozaev--Palais--Smale sequence~$(\psi_n)$ at the level~$\Lambda_I(a)$, by Lemma~\ref{lemma:L2 bounded PPS}.
    Due to Lemma~\ref{PPS condition for beta>3}, we can further extract a subsequence converging strongly in~$H^{1/2}$. 
    The limit of such a convergent subsequence is then a classical solution, namely a critical point of~$J_a$ at the level~$\Lambda_I(a)$. 
    
\end{proof}

\begin{proof}[Proof of Theorem~\ref{thm:existence below m}]
    For each~$n> \frac{2}{m}$, take~$I_n=[\frac{1}{n},m-\frac{1}{n}]$.  
    By Theorem~\ref{thm:existenct on I}, there exists a set~$N_n$ with measure zero, such that for any~$a\in I_n\setminus N_n$, the level~$\Lambda_{I_n}(a)$ is a critical level. 
    Now let 
    \begin{align}
        N_\infty =\bigcup_{n=\left\lfloor\frac2m\right\rfloor+1}^\infty N_n
    \end{align}
    which is again of measure zero, and for each~$a\in (0,m)\setminus N_\infty$, there exists an~$n$ such that~$a\in I_n \setminus N_n$ so that we can find a nonzero critical point for~$J_a$, which is a nonzero solution of~\eqref{eq:NDE-spatial}.
\end{proof}

\section{Existence for high frequency}\label{sect:higher frequency}

In this section we will obtain solutions of~\eqref{eq:NDE-spatial} for larger values of the frequency~$a$.
To this aim we consider solutions with a fixed angular behavior in the third coordinate, which is legal if the nonlinearity~$F$ obeys some additional symmetry assumptions. 
This is similar to the reduction from spacetime equation~\eqref{eq:NDE-spacetime} on~$\R^{3+1}$ to the spatial equation~\eqref{eq:NDE-spatial} on~$\R^3$: in the same way we can reduce the nonlinear Dirac equation~\eqref{eq:NDE-spatial} posed on~$\T^3$ to another nonlinear Dirac equation on~$\T^2$.
Note that the structure of the equation, as well as the spectral properties of the Dirac operator, is affected, see~\cite{WuZhang2027splitting}. 
Combining this reduction with the monotonicity trick again, we expect to enlarge the existence regime in terms of the temporal frequency~$a$. 

In terms of the results in~\cite{WuZhang2027splitting}, one might expect the existence of solutions for almost every~$a>0$.
This is, unfortunately, not within our reach yet, since a nontrivial local linking structure still poses some constraints in~$a$, as we will see later. 
We start with a quick review on the reduction process.

In this section we are interested in solutions of the form
\begin{align}
    \psi(x_1,x_2,x_3)=\varphi(x_1,x_2)e^{i\zeta x_3}
\end{align}
where~$\zeta\in\R$ is to be determined later.
Under the hypothesis (F0') on~$F$, we see that the function~$\varphi(x_1,x_2)$, which can be viewed as a spinor defined on~$\T^2$, satisfies the equation 
\begin{align}\label{eq:NDE on T2}
    \mathbf{D}_{\mathbb{T}^2}\varphi - a\varphi - \partial F = 0
\end{align}
where~$\p F$ still denotes the Nemitski operator applied to~$\varphi$, and 
\begin{align}
    \pD_{\T^2} \coloneqq  -i\sum_{k=1}^2 \gamma^0\gamma^k\p_k +\zeta\gamma^0\gamma^3+m\gamma^0. 
\end{align}
The spectral properties are investigated in~\cite{WuZhang2027splitting}, which we briefly recall here. 
\begin{lemma}\label{lemma:spectrum DT2}
Let~\(\mathbb{T}^2 =\faktor{\R^2}{\Gamma(\ell_1,\ell_2)}\) be equipped with the trivial spin structure.
\begin{enumerate}
    \item The spectrum of~$-i\sum_{k=1}^2 \gamma^0\gamma^k\p_k$ is\begin{align}
        \operatorname{Spect}(  -i\sum_{k=1}^2 \gamma^0\gamma^k\p_k ) = \{\pm 2\pi|\zeta^*| \mid \zeta^* \in \Gamma(\ell_1, \ell_2)^* \subset \mathbb{R}^2\}
    \end{align}
    \item The spectrum of~$\mathbf{D}_{\mathbb{T}^2}$ is
    \begin{align}
        \operatorname{Spect}(\mathbf{D}_{\mathbb{T}^2}) = \left\{ \pm\sqrt{\zeta^2 + \lambda^2 + m^2} \mid \lambda \in \operatorname{Spect}(  -i\sum_{k=1}^2 \gamma^0\gamma^k\p_k ) \right\}
    \end{align}
with multiplicities given by
\begin{align}
    \operatorname{Multi}(\mathbf{D}_{\mathbb{T}^2}; \sqrt{\zeta^2 + \lambda^2 + m^2}) = \operatorname{Multi}(\mathbf{D}_{\mathbb{T}^2}; -\sqrt{\zeta^2 + \lambda^2 + m^2}) = \operatorname{Multi}(  -i\sum_{k=1}^2 \gamma^0\gamma^k\p_k ; \lambda),
\end{align}
    for any~\(\lambda \in \operatorname{Spect}(  -i\sum_{k=1}^2 \gamma^0\gamma^k\p_k ) \setminus \{0\}\), while
    \begin{align}
        \operatorname{Multi}(\mathbf{D}_{\mathbb{T}^2}; \sqrt{\zeta^2 + m^2}) = \operatorname{Multi}(\mathbf{D}_{\mathbb{T}^2}; -\sqrt{\zeta^2 + m^2}) = 2.
    \end{align}
\end{enumerate}

\end{lemma}

We now work on the space 
\begin{align}
    H^{\frac{1}{2}}(\T^2,\C^4)=\braces{\varphi\in L^2(\T^2,\C^4) \; \mid \; \|\varphi\|_{H^{\frac{1}{2}}(\mathbb{T}^2,\mathbb{C}^4)} \equiv \parenthesis{ \|\varphi\|_{L^2(\mathbb{T}^2,\mathbb{C}^4)}^2 + \| |\pD_{\T^2}|^{\frac{1}{2}} \varphi \|_{L^2(\mathbb{T}^2,\mathbb{C}^4)}^2 }^{\frac{1}{2}} <+\infty  },
\end{align}
on which we can define~$|\D_{\T^2}|$ and~$|\mathbf{D}_{\mathbb{T}^2}|$ using the spectral measures as before.
The norm
\begin{align}
    \tnorm{\varphi}_{H^{1/2}(\mathbb{T}^2,\mathbb{C}^4)} \coloneqq  \||\mathbf{D}_{{\mathbb{T}}^2}|^{1/2}\varphi\|_{L^2(\mathbb{T}^2,\mathbb{C}^4)}
\end{align}
is again equivalent to the standard norm~$||\cdot||_{H^\frac{1}{2}(\mathbb{T}^2,\mathbb{C}^4)}$. 
To distinguish this case from the case of~\(\mathbb{T}^3\), we denote~\(H^{\frac{1}{2}}(\mathbb{T}^2, \mathbb{C}^4)\) simply as~\(H^{\frac{1}{2}}_{\mathbb{T}^2}\).
The projections onto the subspaces generated by eigenspinors corresponding to positive and negative eigenvalues of~$\pD_{\mathbb{T}^2}$ are 
\begin{align}
    P^{+}_\zeta \coloneqq  \frac{1}{2}(I+ \mathbf{D}_{\mathbb{T}^2}| \mathbf{D}_{\mathbb{T}^2}|^{-1}),\quad \mbox{resp. } \quad 
P^{-}_\zeta \coloneqq  \frac{1}{2}(I- \mathbf{D}_{\mathbb{T}^2}| \mathbf{D}_{\mathbb{T}^2}|^{-1}).
\end{align}
According to the positive and negative spectral decomposition of~\(\mathbf{D}_{\mathbb{T}^2}\), we have
\begin{align}
    H^{\frac{1}{2}}(\mathbb{T}^2,\mathbb{C}^4)=H_{\mathbb{T}^2}^{\frac{1}{2}} = H_{\mathbb{T}^2}^{\frac{1}{2},+} \oplus H_{\mathbb{T}^2}^{\frac{1}{2},-},
\end{align}
where
\begin{align}
    H^{\frac{1}{2},+}_{\mathbb{T}^2}=P_\zeta^+H^\frac{1}{2}_{\mathbb{T}^2},\quad H^{\frac{1}{2},-}_{\mathbb{T}^2}=P_\zeta^-H^\frac{1}{2}_{\mathbb{T}^2}.
\end{align}
Note that~$\mathbf{D}_{{\mathbb{T}}^2}$ is a first-order elliptic operator, and for a spinor~$\varphi\in H^\frac{1}{2}(\mathbb{T}^2,\mathbb{C}^4)$,
\begin{align}
\mathbf{D}_{{\mathbb{T}}^2}\varphi=\mathbf{D}_{{\mathbb{T}}^2}P_\zeta^+\varphi+\mathbf{D}_{{\mathbb{T}}^2}P_\zeta^-\varphi=|\mathbf{D}_{\mathbb{T}^2}|P_\zeta^+\varphi-|\mathbf{D}_{\mathbb{T}^2}|P_\zeta^-\varphi
\end{align}
is only an element in~$H^{-\frac{1}{2}}$. As usually done in analysis, we can make sense of it via the duality pairing~$\langle \mathbf{D}_{\mathbb{T}^2}\varphi, \varphi \rangle_{H_{\mathbb{T}^2}^{-1/2} \times H_{\mathbb{T}^2}^{1/2}} \in \mathbb{R}$, and write 
\begin{align}
    \int_{\mathbb{T}^2}\langle \mathbf{D}_{\mathbb{T}^2}\varphi, \varphi \rangle\dv_{\mathbb{T}^2}\coloneqq \langle \mathbf{D}_{\mathbb{T}^2}\varphi, \varphi \rangle_{H_{\mathbb{T}^2}^{-1/2} \times H_{\mathbb{T}^2}^{1/2}}\in \mathbb{R}.
\end{align}
With~$\zeta\in \mathbb{Z}\frac{2\pi}{\ell_3}$ fixed, we are ready to consider the functional~$J_{\zeta,a}:H^\frac{1}{2}(\mathbb{T}^2,\mathbb{C}^4)\xrightarrow{}\mathbb{R}$, defined by 
\begin{align}
    J_{\zeta,a}(\varphi) = \frac{1}{2}\left(\tnorm{\varphi^+}_{H_{\mathbb{T}^2}^{1/2}}^2 -\tnorm{\varphi^-}_{H_{\mathbb{T}^2}^{1/2}}^2\right) - \frac{a}{2}\|\varphi\|_2^2 - \int_{\mathbb{T}^2} F(x_1,x_2, \varphi).
\end{align}
Choose~$e \in H_{\mathbb{T}^2}^\frac{1}{2}$ such that 
\begin{align}
\mathbf{D}_{\mathbb{T}^2}e=\sqrt{\zeta^2+m^2}e,~\tnorm{e}_{H_{\mathbb{T}^2}^{1/2}}=1,~\|e\|_2^2=\frac{1}{\sqrt{\zeta^2+m^2}}.
\end{align}
Note that~$e$ is a constant spinor. 
Let
\begin{align}
    \mathscr{C}_{\mathbb{T}^2}(R) &= \{\varphi^- + te : \varphi^- \in H_{\mathbb{T}^2}^{\frac{1}{2},-}, ~\tnorm{\varphi^-}_{H_{\mathbb{T}^2}^{1/2}} \le R,~ 0 \le t \le R\},\\
\mathscr{S}_{\mathbb{T}^2}^+(r) &= \{\varphi^+ \in H_{\mathbb{T}^2}^{\frac{1}{2},+} : \tnorm{\varphi^+}_{H_{\mathbb{T}^2}^{1/2}} = r\},
\end{align}
where~\(\partial \mathscr{C}_{\mathbb{T}^2}\) is the relative boundary in~\(H_{\mathbb{T}^2}^{\frac{1}{2},-} \oplus \mathbb{R}e\).

\begin{lemma}\label{important estimate}
    Let~$E_{\sqrt{\zeta^2+m^2}}=\ker(\mathbf{D}_{\mathbb{T}^2} - \sqrt{\zeta^2+m^2} \Id)$. Then, for every~$\varphi\in H_{\mathbb{T}^2}^{\frac{1}{2},-}\oplus E_{\sqrt{\zeta^2+m^2}}$, we have 
    \begin{align}
    \langle(\mathbf{D}_{\mathbb{T}^2}-|\zeta| - m\gamma^0)\varphi,\varphi \rangle_{H_{\mathbb{T}^2}^{-1/2} \times H_{\mathbb{T}^2}^{1/2}}
         \le 0.
    \end{align}
\end{lemma}
\begin{proof}
    By lemma~\ref{lemma:spectrum DT2},~$\sqrt{\zeta^2+m^2}$ 
    is the smallest positive eigenvalue of~$\mathbf{D}_{\mathbb{T}^2}$. 
    For~$\varphi=\varphi^-+t\varphi_\zeta\in H_{\mathbb{T}^2}^{\frac{1}{2},-}\oplus E_{\sqrt{\zeta^2+m^2}}$,
since~\(\mathbf{D}_{\mathbb{T}^2}\varphi_\zeta = \sqrt{\zeta^2+m^2}\varphi_\zeta\), we obtain~\(-\Delta_{\mathbb{T}^2}\varphi_\zeta = 0\). Hence
\begin{align}
    \langle -i\sum_{k=1}^2 \gamma^0\gamma^k\p_k\varphi, \varphi \rangle_{H_{\mathbb{T}^2}^{-1/2}\times H_{\mathbb{T}^2}^{1/2}}  &=  \langle -i\sum_{k=1}^2 \gamma^0\gamma^k\p_k\varphi^-, \varphi^- \rangle_{H_{\mathbb{T}^2}^{-1/2}\times H_{\mathbb{T}^2}^{1/2}}\\
    &=\langle \mathbf{D}_{\mathbb{T}^2}\varphi^-, \varphi^-\rangle_{H_{\mathbb{T}^2}^{-1/2}\times H_{\mathbb{T}^2}^{1/2}}  -
     \langle (\zeta\gamma^0\gamma^3+m\gamma^0)\varphi^-, \varphi^-\rangle_{H_{\mathbb{T}^2}^{-1/2}\times H_{\mathbb{T}^2}^{1/2}}\\
&\leq -\sqrt{\zeta^2+m^2} \|\varphi^-\|_{L^2}^2 + \sqrt{\zeta^2+m^2} \|\varphi^-\|_{L^2}^2 \\
&= 0.
\end{align}
Since the operator \(\gamma^0\gamma^3\) is self-adjoint and has operator norm one, we have 
\begin{align*}
 \langle (\mathbf{D}_{\mathbb{T}^2} - m\gamma^0)\varphi, \varphi
 \rangle_{H_{\mathbb{T}^2}^{-1/2} \times H_{\mathbb{T}^2}^{1/2}}
        & = 
         \langle -i\sum_{k=1}^2 \gamma^0\gamma^k\p_k\varphi^-, \varphi^-
 \rangle_{H_{\mathbb{T}^2}^{-1/2} \times H_{\mathbb{T}^2}^{1/2}}
 +
 \zeta\langle \gamma^0\gamma^3\varphi, \varphi
 \rangle_{H_{\mathbb{T}^2}^{-1/2} \times H_{\mathbb{T}^2}^{1/2}}
 \\
&\leq |\zeta| \|\varphi\|_{L^2}^2. 
\end{align*}
\end{proof}

\begin{lemma}\label{lemma:level separation on T2}
  Fix~$I=[a_-,a_+]\subset (|\zeta|,\sqrt{\zeta^2+m^2})$. There exist~$R>0$,~$r \in (0, R)$ and~$c_* > 0$ such that for all~$a \in I$, we have
\begin{enumerate}
    \item[(i)]~$J_{\zeta,a}|_{\mathscr{S}_{\mathbb{T}^2}^+(r)} \ge c_*$,
    \item[(ii)]~$J_{\zeta,a}|_{\p\mathscr{C}_{\mathbb{T}^2}(R)}\leq 0$,
    \item [(iii)]~$\sup\limits_{\mathscr{C}_{\mathbb{T}^2}(R)} J_{\zeta,a} \le \frac{1}{2}R^2$.
\end{enumerate}
\end{lemma}

\begin{proof}
By lemma~\ref{important estimate}, for~$\varphi\in \mathscr{C}_{\mathbb{T}^2}(R)$, we have 
\begin{align}
     \langle (\mathbf{D}_{\mathbb{T}^2}-a)\varphi,\varphi \rangle_{H_{\mathbb{T}^2}^{-1/2} \times H_{\mathbb{T}^2}^{1/2}}\le (|\zeta|-a)\|\varphi\|_2^2+m\int_{\mathbb{T}^2}\bar{\varphi}\varphi
\end{align}
For~$\varphi\in \partial\mathscr{C}_{\mathbb{T}^2}(R)$. First consider~$\varphi=\varphi^-+Re$ with~$\tnorm{\varphi^-}_{H^\frac{1}{2}_{\mathbb{T}^2}}\le R$. 
If~$ \langle (\mathbf{D}_{\mathbb{T}^2}-a)\varphi,\varphi \rangle_{H_{\mathbb{T}^2}^{-1/2} \times H_{\mathbb{T}^2}^{1/2}}<0$, we have 
\begin{align}
    J_{\zeta,a}(\varphi)
    =\frac{1}{2} \langle (\mathbf{D}_{\mathbb{T}^2}-a)\varphi,\varphi \rangle_{H_{\mathbb{T}^2}^{-1/2} \times H_{\mathbb{T}^2}^{1/2}}
    -\int_{\mathbb{T}^2}F(x_1,x_2,\varphi)\le 0.
\end{align}
If~$ \langle (\mathbf{D}_{\mathbb{T}^2}-a)\varphi,\varphi \rangle_{H_{\mathbb{T}^2}^{-1/2} \times H_{\mathbb{T}^2}^{1/2}}\ge0$, by~$a\ge a_->|\zeta|$, we have  
\begin{align}
    \int_{\mathbb{T}^2}\bar{\varphi}\varphi
    \ge \frac{a_--|\zeta|}{m}\|\varphi\|_2^2
    =\frac{a_--|\zeta|}{m}(\|\varphi^-\|_2^2+\|Re\|_2^2)
    \ge \frac{a_--|\zeta|}{m}\frac{R^2}{\sqrt{\zeta^2+m^2}}.
\end{align}
By (F4'), we obtain
\begin{align}
\int_{\mathbb{T}^2}F(x_1,x_2,\varphi)&\ge A_3\int_{T^2}|\bar{\varphi}\varphi|^\nu-A_4|\mathbb{T}^2|\\
    &\ge A_3|\mathbb{T}^2|^{1-\nu}|\int_{\mathbb{T}^2}\bar{\varphi}\varphi|^\nu-A_4|\mathbb{T}^2|\\
    &\ge A_3|\mathbb{T}^2|^{1-\nu}(\frac{R^2(a_--|\zeta|)}{m\sqrt{\zeta^2+m^2}})^\nu-A_4|\mathbb{T}^2|.
\end{align}
Hence 
\begin{align}
    J_{\zeta,a}(\varphi)\le \frac{1}{2}R^2-A_3|\mathbb{T}^2|^{1-\nu}(\frac{a_--|\zeta|}{m\sqrt{\zeta^2+m^2}})^\nu R^{2\nu}+A_4|\mathbb{T}^2|.
\end{align}
Take R large enough such that~$\frac{1}{2}R^2-A_3|\mathbb{T}^2|^{1-\nu}(\frac{a_--|\zeta|}{m\sqrt{\zeta^2+m^2}})^\nu R^{2\nu}+A_4|\mathbb{T}^2|\le0$.

Second consider~$\varphi=\varphi^-+te$ with~$\tnorm{\varphi^-}_{H^\frac{1}{2}_{\mathbb{T}^2}}=R$ and~$0<t<R$, we have 
\begin{align}
    J_{\zeta,a}(\varphi^-+te)\le \frac{1}{2}(t^2-R^2)\le 0.
\end{align}

Then consider~$t=0$, we have~$\varphi=\varphi^-\in H^{\frac{1}{2},-}_{\mathbb{T}^2}$ with~$\tnorm{\varphi^-}_{H^\frac{1}{2}_{\mathbb{T}^2}}\le R$, hence
\begin{align}
    J_{\zeta,a}(\varphi)\le 0.
\end{align}

For~$\varphi\in \mathscr{S}_{\mathbb{T}^2}^+(r)$, by (F1'), we have
\begin{align}
    J_{\zeta,a}(\varphi)
    \ge \frac{1}{2}(1-\frac{a_+}{\sqrt{\zeta^2+m^2}})\tnorm{\varphi}_{H_{\mathbb{T}^2}^{1/2}}^2
    -C(\tnorm{\varphi}_{H_{\mathbb{T}^2}^{1/2}}^{\alpha_1}+\tnorm{\varphi}_{H_{\mathbb{T}^2}^{1/2}}^{\alpha_2}).
\end{align}
Since~$\alpha_2\geq \alpha_1>2$, we may choose~$r>0$ small so that
\begin{align}
    J_{\zeta,a}|_{\mathscr{S}_{\mathbb{T}^2}^+(r)} \ge c_*
\end{align}
for some~$c_*>0$. 

For~$\varphi\in \mathscr{C}_{\mathbb{T}^2}(R)$, we have 
\begin{align}
    J_{\zeta,a}(\varphi)&=\frac{1}{2}\tnorm{\varphi^+}_{H^\frac{1}{2}_{\mathbb{T}^2}}^2-\frac{1}{2}\tnorm{\varphi^-}_{H^\frac{1}{2}_{\mathbb{T}^2}}^2-\frac{a}{2}\|\varphi\|_2^2-\int_{\mathbb{T}^2}F(x_1,x_2,\varphi)\\
    &\le \frac{1}{2}\tnorm{te}_{H^\frac{1}{2}_{\mathbb{T}^2}}^2\le \frac{1}{2}R^2.
\end{align}
\end{proof}

Analogously to the case in~\(\mathbb{T}^3\), we define the corresponding augmented spaces and auxiliary functions by setting
\begin{align}
    X_{\mathbb{T}^2}=\mathbb R\times H^\frac{1}{2}(\mathbb T^2,\mathbb C^4),
    \quad  \|(\theta,\varphi)\|_{X_{\mathbb{T}^2}}^2=\theta^2+\tnorm{\varphi}_{H^{1/2}_{\mathbb{T}^2}}^2.
\end{align}
The space~$H^\frac{1}{2}_{\mathbb{T}^2}$ is embedded into~\(X_{\mathbb{T}^2}\) through
\begin{align}
    i:H_{\mathbb{T}^2}^\frac{1}{2}\to X_{\mathbb{T}^2},\qquad i(\varphi)=(0,\varphi).
\end{align}
Set~$p(\theta,\varphi)=e^{\theta}\varphi$. The augmented functional on~\(X_{\mathbb{T}^2}\) is 
\begin{align}
    \widetilde J_{\zeta,a}(\theta,\varphi)=J_{\zeta,a}(p(\theta,\varphi))=J_{\zeta,a}(e^{\theta}\varphi). 
\end{align}
The gradient of~$\widetilde{J}_{\zeta,a}$ is  
\begin{align}
    \nabla^{X_{\mathbb{T}^2}} \tilde{J}_{\zeta,a}(\theta, \varphi) 
    =& (dJ_{\zeta,a}(e^{\theta}\varphi)[e^{\theta}\varphi], e^\theta \nabla^{H^{1/2}_{\mathbb{T}^2}} J_{\zeta,a}(e^{\theta}\varphi)) \\
    =&  (0, e^{2\theta} (P_\zeta^+-P_\zeta^-) \varphi) - \mathcal{K}_{\zeta,a}(\theta, \varphi) 
\end{align}
where~$\mathcal{K}_{\zeta,a}(\theta, \varphi) = (-dJ_{\zeta,a}(e^{\theta}\varphi)[e^{\theta}\varphi], e^\theta K_{\zeta,a}(e^{\theta}\varphi))$ and 
\begin{align}
     K_{\zeta,a}(\varphi)
     =(P_\zeta^+ - P_\zeta^-)\varphi-\nabla^{H^{1/2}_{\mathbb{T}^2}} J_{\zeta,a}(\varphi)
     =|\mathbf{D}_{\mathbb{T}^2}|^{-1}(a \varphi + \p_\varphi F(x,\varphi )).
\end{align}
As in the three-dimensional case, the compact embedding~$H^\frac{1}{2}_{\mathbb{T}^2}\hookrightarrow L^{\alpha_2}(\mathbb{T}^2)$, valid since~$\alpha_2<4$, together with the growth bound in~(F2'), implies that~$K_{\zeta,a}$ is compact.
\ 

The notion of admissible vector fields can also be extended to this setting. 
A vector field~\(W\) on~\(X_{\mathbb{T}^2}\) is called an admissible vector field of~$\mathbb{T}^2$ if it has the form
    \begin{align}
    W(\theta,\varphi)
	=
	\eta(\theta,\varphi)
	\bigl((0,e^{2\theta}(P_\zeta^+-P_\zeta^-)\varphi)-\tilde{\mathcal K}(\theta,\varphi)\bigr),
    \end{align}
where 
	\begin{enumerate}
		\item[(W1)]
		$\eta:X_{\mathbb{T}^2}\to[0,1]$ is locally Lipschitz,
		
		\item[(W2)]
		$\tilde{\mathcal K}:X_{\mathbb{T}^2}\to X_{\mathbb{T}^2}$ is locally Lipschitz and compact,
		
		\item[(W3)]
		$W(0,\varphi)=0$ for every~$\varphi\in\partial\mathscr C_{\mathbb{T}^2}(R)$,
		
		\item[(W4)]
		$\|W(z)\|_{X_{\mathbb{T}^2}}\le1$ for every~$z\in X_{\mathbb{T}^2}$.
	\end{enumerate}
The vector field~$-W$ generates a global flow~$\phi_t^W:X_{\mathbb{T}^2}\to X_{\mathbb{T}^2}$ such that
\begin{align}
    \begin{cases}
        \frac{\p\phi^W_t(z)}{\p t} = - W(\phi^W_t(z)), & \quad \forall z \in X_{\mathbb{T}^2}, \; \forall t\geq 0, \\
        \phi^W_0(z)=z, & \quad \forall z\in X_{\mathbb{T}^2}.
    \end{cases}
\end{align}
The flow maps induce deformations on the space~\(H_{\mathbb{T}^2}^{1/2}\) through
\begin{align}
    \Phi_t^W=p\circ \phi_t^W\circ i,
\end{align}
and finite compositions of such maps constitute the new deformation class 
\begin{align}
    \Gamma_{\zeta,I}\coloneqq \braces{ \Phi^{W_k}_{t_k}\circ \cdots\circ \Phi^{W_1}_{t_1} \mid W_j \mbox{ is an admissible vector field}, t_j\geq 0, \; k\in\mathbb{N} }.
\end{align}
With the empty composition being understood as the identity map, this class~\(\Gamma_{\zeta,I}\) is nonempty. 

We need to clarify the structure of the deformations and prove the intersection property. 
As they are handled in a similar way to the~\(\mathbb{T}^3\) case,  we only highlight the modifications due to the dimension change.

\begin{lemma}\label{lem:deformation-structure of T2}
Every~$\gamma\in\Gamma_{\zeta,I}$ is continuous on~\(H^\frac{1}{2}({\mathbb{T}^2},\mathbb{C}^4)\), restricts to the identity on ~$\partial\mathscr C_{\mathbb{T}^2}(R)$, and maps bounded sets into
bounded sets. Moreover, there exist continuous maps
\begin{align}
     u_\gamma:H_{\mathbb{T}^2}^\frac{1}{2}\to\mathbb R,
    \qquad
    C_\gamma:H_{\mathbb{T}^2}^\frac{1}{2}\to H_{\mathbb{T}^2}^{\frac{1}{2},-},
\end{align}
such that
\begin{align}
     P_\zeta^-\gamma(\varphi)
    =
    e^{u_\gamma(\varphi)}P_\zeta^-\varphi+\mathcal C_\gamma(\varphi),
    \qquad \varphi\in H_{\mathbb{T}^2}^\frac{1}{2}.
\end{align}
The function~$u_\gamma$ is bounded, and~
$C_\gamma$ is compact.

If
\begin{align}
    \gamma
    =
    \Phi_{t_k}^{W_k}\circ\cdots\circ\Phi_{t_1}^{W_1},
    \qquad
    T_\gamma=\sum_{j=1}^k t_j,
\end{align}
then
\begin{align}
    \tnorm{\gamma(\varphi)}_{H_{\mathbb{T}^2}^\frac{1}{2}}
    \le e^{T_\gamma}\bigl(\tnorm{\varphi}_{H_{\mathbb{T}^2}^\frac{1}{2}}+T_\gamma\bigr)
    \qquad\text{for every }\varphi\in H_{\mathbb{T}^2}^\frac{1}{2}.
\end{align}
\end{lemma}

\begin{proof}
    This proof differs from that of Lemma~\ref{lem:deformation-structure} only in the underlying space~\(H_{\mathbb{T}^2}^{1/2}\) and the projection~\(P_\zeta^-\), where~\(\zeta\) is fixed. 
    Because the argument relies on the functional estimates in Lemma~\ref{lemma:level separation on T2} and the vector field, the entire argument can be transferred directly.
\end{proof}

\begin{lemma}
\label{lem:spectral-intersection of T2}
For every~$\gamma\in\Gamma_{\zeta,I}$,
\begin{align}
    \gamma(\mathscr C_{\mathbb{T}^2}(R))\cap \mathscr{S}_{\mathbb{T}^2}^+(r)\ne\varnothing.
\end{align}
\end{lemma}

\begin{proof}
    The proof differs from that of Lemma~\ref{lem:spectral-intersection} only in the~\(\zeta\)-dependent direct sum decomposition~$H_{\mathbb{T}^2}^{1/2} = H_{\mathbb{T}^2}^{1/2,+} \oplus H_{\mathbb{T}^2}^{1/2,-}$, where~\(\zeta\) is a fixed constant. By substituting Lemma~\ref{lem:deformation-structure of T2} for Lemma~\ref{lem:deformation-structure}, the result follows directly.
\end{proof}

For~$a\in I=[a_-,a_+]\subset (|\zeta|,\sqrt{\zeta^2+m^2})$, define
\begin{align}
     \Lambda_{\zeta,I}(a)
    \coloneqq
    \inf_{\gamma\in\Gamma_{\zeta,I}}
    \sup_{\varphi\in\mathscr C_{\mathbb{T}^2}(R)}J_{\zeta,a}(\gamma(\varphi)).
\end{align}
\begin{lemma}

\label{prop:minimax-properties of T2}
The minimax value~$\Lambda_{\zeta,I}$ has the following properties:
\begin{enumerate}
    \item[(i)]
    For every~$a\in I$,
\begin{align}
    0<c_*\le \Lambda_{\zeta,I}(a)
        \le C_*\equiv \frac{1}{2}R^2.
\end{align}
    \item[(ii)]
    The function~$\Lambda_{\zeta,I}$ is nonincreasing on~$I$.

    \item[(iii)]
    The function~$\Lambda_{\zeta,I}$ is upper semicontinuous on~$I$.
\end{enumerate}

\end{lemma}

\begin{proof}
    The proof is identical to that of Lemma~\ref{lemma:minimax-properties}, with the only difference being the underlying space. 
\end{proof}

\begin{lemma}\label{lem:deformation of T2}
Fix~\(a\in I\) and~\(\mu,\rho,\tau>0\). There exists
~$\varepsilon_0=\varepsilon_0(\mu,\rho,\tau)\in(0,\mu/2)$
with the following property. Let~\(0<\varepsilon\le\varepsilon_0\) and
let~\(U\subset H^\frac{1}{2}_{\mathbb{T}^2}\) be a nonempty bounded set satisfying
\begin{align}
     \sup_UJ_{\zeta,a}\le\mu+\varepsilon.
\end{align}
Suppose that~\(\{\varphi\in U| J_{\zeta,a}(\varphi)\ge\mu-\varepsilon\}\ne\varnothing\) and that on the set
\begin{align}
    \mathcal U:=\{z\in X_{\mathbb{T}^2}||\tilde{J}_{\zeta,a}(z) - \mu| \le 2\varepsilon, \quad \mathrm{dist}_{X_{\mathbb{T}^2}}(z,\{0\}\times\{\varphi\in U| J_{\zeta,a}(\varphi)\ge\mu-\varepsilon\}) \le 2\rho\},
\end{align}
we have
\begin{align}
 \|\nabla^{X_{\mathbb{T}^2}} \tilde{J}_{\zeta,a}(z)\|_{X_{\mathbb{T}^2}} \ge \tau.
\end{align}
Then there exists~\(\gamma\in\Gamma_{\zeta,I}\) such that
\begin{align}
  J_{\zeta,a}(\gamma(\varphi))\le J_{\zeta,a}(\varphi)\quad \forall \varphi\in H_{\mathbb{T}^2}^\frac{1}{2}, & & \mbox{ and } \qquad
 \sup_{\gamma(U)}J_{\zeta,a}\le\mu-\varepsilon.
\end{align}
If~\(\{\varphi\in U| J_{\zeta,a}(\varphi)\ge\mu-\varepsilon\}=\varnothing\), the identity map meets the requirement.
\end{lemma}

\begin{proof}
        The proof is identical to that of Lemma~\ref{lem:deformation}. The only difference is that the standard pseudo-gradient flow is now constructed on the augmented space~\(X_{\mathbb{T}^2}\) using the~\(\zeta\)-dependent projections~\(P_\zeta^\pm\). 
\end{proof}

\begin{lemma}\label{L^2bounded PPS of T2}
   Suppose~$\Lambda_{\zeta,I}$ is differentiable at~$a_0\in (a_-,a_+)$. 
    Then there exists a sequence~\(\{\varphi_n\} \subset H^\frac{1}{2}(\T^2,\C^4)\) such that
\begin{align}
    J_{\zeta,a_0}(\varphi_n) \longrightarrow \Lambda_{\zeta,I}(a_0),
    \quad \tnorm{dJ_{\zeta,a_0}(\varphi_n)}_{H_{\mathbb{T}^2}^{-1/2}} \longrightarrow 0,
\quad dJ_{\zeta,a_0}(\varphi_n)[\varphi_n] \longrightarrow 0,
\end{align}
and
\begin{align}
     \|\varphi_n\|_2^2 \le 3(|\Lambda_{\zeta,I}'(a_0)|+1).
\end{align}
\end{lemma}

\begin{proof}
       The proof parallels the~\(\mathbb{T}^3\) case, differing only in the underlying space~\(H_{\mathbb{T}^2}^{1/2}\), the ~\(\zeta\)-dependent projection~\(P_\zeta^\pm\), and a norm inequality
       \begin{align}
           \|\varphi\|_2^2\le \frac{1}{\sqrt{\zeta^2+m^2}}\tnorm{\varphi}_{H^\frac{1}{2}_{\mathbb{T}^2}}^2.
       \end{align}
\end{proof}

\begin{lemma}\label{PPS condition for beta>3 of T2}
  Assume~\(\beta > 2\). Let~$\{\varphi_n\}$ be a sequence in~$H^\frac{1}{2}_{\mathbb{T}^2}$ satisfying
\begin{align}
     J_{\zeta,a}(\varphi_n)\xrightarrow{}c,\quad dJ_{\zeta,a}(\varphi_n)\xrightarrow{}0,\quad dJ_{\zeta,a}(\varphi_n)[\varphi_n]\xrightarrow{}0,\quad \sup_n\|\varphi_n\|_2<\infty.
\end{align}
 Then~\(\{\varphi_n\}\) possesses a strongly convergent subsequence in~\(H_{\mathbb{T}^2}^{\frac{1}{2}}\).
\end{lemma}

\begin{proof}
    	As in the proof of Lemma~\ref{PS condition for beta>7/2} and Lemma~\ref{PPS condition for beta>3},
        the asymptotic
Pohozaev condition and (F3') imply that
        \begin{align}
                \sup_n\int_{\mathbb T^2}F(x,\varphi_n)<+\infty,
        \end{align}
        and
\begin{align}
    \int_{\mathbb{T}^2} F(x, \varphi_n)^{1/\beta} |\varphi_n| |(P_\zeta^+-P_\zeta^-)\varphi_n| 
    \le (\int_{\mathbb{T}^2}F(x,\varphi_n)dx)^{1/\beta} \|\varphi_n\|_{q} \|(P_\zeta^+-P_\zeta^-)\varphi_n\|_{q},
\end{align}
where~$\varphi_n\in H_{\mathbb{T}^2}^\frac{1}{2},~q=\frac{2\beta}{\beta-1}$. In~$\mathbb{T}^2$, we choose the Sobolev embedding~\(H_{\mathbb{T}^2}^{1/2} \hookrightarrow L^4\), applying the~\(L^2-L^4\) interpolation~$\frac{1}{q}=\frac{1-\eta}{2}+\frac{\eta}{4}$ to obtain
\begin{align}
    \|\varphi_n\|_{q} \|(P_\zeta^+-P_\zeta^-)\varphi_n\|_{q} 
    &\le \|\varphi_n\|_2^{1-\eta}\|\varphi_n\|_4^\eta\|(P_\zeta^+-P_\zeta^-)\varphi_n\|_2^{1-\eta}\|(P_\zeta^+-P_\zeta^-)\varphi_n\|_4^\eta\\
    &\le C\|\varphi_n\|_2^{2(1-\eta)}\tnorm{\varphi_n}_{H_{\mathbb{T}^2}^{1/2}}^\eta\tnorm{(P_\zeta^+-P_\zeta^-)\varphi_n}_{H_{\mathbb{T}^2}^{1/2}}^\eta\\
    &=C\|\varphi_n\|_2^{2(1-\eta)}\tnorm{\varphi_n}_{H_{\mathbb{T}^2}^{1/2}}^{2\eta}.
\end{align}
Next, in the same way as in the proofs of Lemma~\ref{PPS condition for beta>3}, we have
\begin{align}
    \tnorm{\varphi_n}_{H_{\mathbb{T}^2}^\frac{1}{2}}^2\le C(1+\tnorm{\varphi_n}_{H_{\mathbb{T}^2}^\frac{1}{2}}+\tnorm{\varphi_n}_{H_{\mathbb{T}^2}^\frac{1}{2}}^\frac{4}{\beta}).
\end{align}
Then similar to Lemma~\ref{PS condition for beta>7/2},
we can show that the corresponding sequence admits a convergent subsequence.
\end{proof}

\begin{thm}\label{thm:existenct on I of T2}
    Let~$I=[a_-,a_+]\subset(|\zeta|,\sqrt{\zeta^2+m^2})$. 
    Then for almost every~$a\in I$, the level~$\Lambda_{\zeta,I}(a)$ is a critical level for~$J_{\zeta,a}$. 
\end{thm}
\begin{proof}
    Fix~$I=[a_-,a_+]\subset (|\zeta|,\sqrt{\zeta^2+m^2})$. Then~$\Lambda_{\zeta,I}$ is differentiable almost everywhere in I. Choose an interior point~$a\in I$ at which~$\Lambda_{\zeta,I}$ is differentiable. By Lemma~\ref{L^2bounded PPS of T2}, 
    there exists a sequence~$\varphi_n\in H_{\mathbb{T}^2}^\frac{1}{2}$ that satisfies
  \begin{align}
       J_{\zeta,a}(\varphi_n)\xrightarrow{}\Lambda_{\zeta,I}(a),\quad dJ_{\zeta,a}(\varphi_n)\xrightarrow{}0,\quad dJ_{\zeta,a}(\varphi_n)[\varphi_n]\xrightarrow{}0,\quad \sup_n\|\varphi_n\|_2<\infty.
  \end{align}
According to lemma~\ref{PPS condition for beta>3 of T2}, there exists a subsequence~$\varphi_{n_k}$ such that
\begin{align}
\varphi_{n_k}\rightarrow\varphi_a, \qquad \mbox{ in } {H_{\mathbb{T}^2}^\frac{1}{2}}. 
\end{align}
Since~$J_{\zeta,a}$ is of class~$C^1$, we have 
\begin{align}
    J_{\zeta,a}(\varphi_a)=\Lambda_{\zeta,I}(a)>0,\quad dJ_{\zeta,a}(\varphi_a)=0.
\end{align}
Hence~$\psi_a(x_1,x_2,x_3)=e^{i\zeta x_3}\varphi_a(x_1,x_2)$ is a nonzero solution of~\eqref{eq:NDE-spatial}.
\end{proof}

\

\begin{proof}[Proof of Theorem~\ref{thm:existence (zeta,sqrt(zeta^2+m^2)}]

Choose N large enough such that~$\frac{2}{N}\le \sqrt{\zeta^2+m^2}-|\zeta|$. For each~$n>N$, set 
\begin{align}
    I_n=[|\zeta|+\frac{1}{n},\sqrt{\zeta^2+m^2}-\frac{1}{n}],\quad n>N.
\end{align}
Then we have
\begin{align}
    \bigcup_{n>N}\text{int}(I_n)=(|\zeta|,\sqrt{\zeta^2+m^2}).
\end{align}
Therefore, except for a countable union of measure-zero sets in the interval~\((|\zeta|, \sqrt{\zeta^2+m^2})\), the original equation admits a nonzero solution.
Taking another union in~$\zeta \in\mathbb{Z}\frac{2\pi}{\ell_3}$, we see that for almost every~$a$ in the set
\begin{align}
    \mathcal{A}=\bigcup_{\zeta\in \mathbb{Z}\frac{2\pi}{\ell_3} }(|\zeta|,\sqrt{\zeta^2+m^2}),
\end{align}
    the original equation admits a nonzero solution, which is~$C^{1,\alpha}$ by standard regularity theory.
\end{proof}

\begin{rmk}\label{rmk:optimal rmk}
For a prescribed nonzero circle mode~$\zeta$, the lower endpoint~$|\zeta|$ is sharp under assumptions {\rm(F0'--F5')}.
Indeed, the Soler nonlinearity~$F(\varphi)=|\bar{\varphi}\varphi|^{3/2}$ satisfies these assumptions with~$\alpha_1=\alpha_2=3$, $\nu=3/2$, $\alpha=1/2$, and~$\beta=3$.
Writing~$s=\bar{\varphi}\varphi$ and~$f(\varphi)=3\operatorname{sgn}(s)|s|^{1/2}$, we have~$\partial_\varphi F(\varphi)=f(\varphi)\gamma^0\varphi$.
In particular,~$|\partial_\varphi F(\varphi)|=3F(\varphi)^{1/3}|\varphi|$.
For the moment, let
\begin{align}
    D_{\mathbb{T}^2}\coloneqq -i\sum_{k=1}^2\gamma^0\gamma^k\partial_k+m\gamma^0.
\end{align}
For a solution of the form~$\psi(x_1,x_2,x_3)=e^{i\zeta x_3}\varphi(x_1,x_2)$, the reduced equation reads
\begin{align}
    \bigl(D_{\mathbb{T}^2}-f(\varphi)\gamma^0\bigr)\varphi+\zeta\gamma^0\gamma^3\varphi=a\varphi.
\end{align}
The Hermitian involution~$\gamma^0\gamma^3$ anticommutes with~$\gamma^0\gamma^1$, $\gamma^0\gamma^2$, and~$\gamma^0$, hence also with the symmetric operator~$D_{\mathbb{T}^2}-f(\varphi)\gamma^0$, since~$f(\varphi)$ acts by multiplication by a real-valued function.
Consequently, the cross term vanishes upon taking the squared~$L^2$-norm of the reduced equation, and we obtain
\begin{align}
    (a^2-\zeta^2)\|\varphi\|_{L^2}^2=\bigl\|\bigl(D_{\mathbb{T}^2}-f(\varphi)\gamma^0\bigr)\varphi\bigr\|_{L^2}^2.
\end{align}
We now exclude the endpoint $|a|=|\zeta|$ for the prescribed
nonzero mode $\zeta$. Set $B=\gamma^0\gamma^3$. If $|a|=|\zeta|$,
the preceding identity gives
\[
    (D_{\mathbb T^2}-f(\varphi)\gamma^0)\varphi=0.
\]
The reduced equation then yields $B\varphi =(a/\zeta)\varphi $, where
$a/\zeta\in\{-1,1\}$. Since $B$ is unitary and
$B\gamma^0=-\gamma^0B$, we have pointwise
\[
    s=\langle\gamma^0\varphi ,\varphi \rangle
     =\langle B\gamma^0\varphi ,B\varphi \rangle
     =-\langle\gamma^0B\varphi ,B\varphi \rangle
     =-s.
\]
Thus $s=0$ and $f(\varphi )=0$, so $D_{\mathbb T^2}\varphi =0$.
Since $D_{\mathbb T^2}^{\,2}=-\Delta_{\mathbb T^2}+m^2$ and
$m>0$, it follows that $\varphi =0$. Hence, for this Soler
nonlinearity, every nonzero solution in the prescribed mode
satisfies $|a|>|\zeta|$. Solutions in other modes may still
exist at frequencies $0<a\leq|\zeta|$.
Indeed, we have seen that taking~$\zeta=0$ in the proof of Theorem~\ref{thm:existence (zeta,sqrt(zeta^2+m^2)} yields a nonzero solution independent of~$x_3$ for almost every~$a\in(0,m)$.
\end{rmk}

\medskip

{\bf Acknowledgement.}
The second author would like to thank Prof. Zhou Jie from CNU for helpful conversations.

\textbf{Declaration of generative AI and AI-assisted technologies in the manuscript preparation process.}
The authors used ChatGPT (OpenAI) to obtain feedback on mathematical arguments and to improve the clarity and presentation of the manuscript.
The authors critically reviewed and revised the resulting material, independently verified the mathematical arguments and references, and accept full responsibility for the accuracy and integrity of the final manuscript.

\textbf{Conflict of Interest} The authors have no conflicts to disclose. 

\textbf{Data Availability Statement} Data sharing is not applicable to this article as no datasets were generated or analyzed during the current study.

\bibliographystyle{plain}
\bibliography{nonlinearDiracEquation}

\end{document}